\documentclass{article}
\usepackage[T1]{fontenc}
\usepackage[english]{babel}
\usepackage[margin=1.in]{geometry}
\usepackage[utf8]{inputenc}
\usepackage{lmodern}
\usepackage{microtype}
\usepackage{dsfont}
\usepackage{amsmath,amssymb,amsfonts,amsthm}
\usepackage{mathtools}
\usepackage{mathrsfs}
\usepackage[square,comma,numbers]{natbib}
\usepackage{graphicx}
\usepackage{enumerate}
\usepackage[font=small]{caption}
\usepackage{subcaption}
\usepackage[dvipsnames]{xcolor}
\usepackage{tikz}
\usepackage[hidelinks]{hyperref}
\numberwithin{equation}{section}

\usepackage{algorithm}
\usepackage{algorithmic}
\usepackage{placeins}
\floatstyle{ruled}
\newfloat{subroutine}{tbp}{los}
\floatname{subroutine}{Subroutine}

\def\cA{{\mathcal A}}  
\def\cD{{\mathcal D}}  
\def\cG{{\mathcal G}} \def\cH{{\mathcal H}} 
 \def\cK{{\mathcal K}} \def\cL{{\mathcal L}}

\def\cP{{\mathcal P}}

 \def\E{\mathbb{E}} 
  
  \def\P{\mathbb{P}}
\def\R{\mathbb{R}}  
  \def\Z{\mathbb{Z}}
 
 \def\sfP{\mathsf{P}}
  
 \renewcommand{\d}{\mathrm{d}}
 
 \newcommand{\dt}{\mathrm{d}t}

\newtheorem*{Def*}{Definition} \newtheorem*{Thm*}{Theorem}
\newtheorem*{Cor*}{Corollary} \newtheorem*{Rmk*}{Remark}
\newtheorem*{Lem*}{Lemma} \newtheorem*{Prop*}{Proposition}
\newtheorem*{Asm*}{Assumption}
\newtheorem{Def}{Definition}[section]
\newtheorem{Thm}[Def]{Theorem} \newtheorem{Cor}[Def]{Corollary}
\newtheorem{Rmk}[Def]{Remark} \newtheorem{Lem}[Def]{Lemma}
\newtheorem{Prop}[Def]{Proposition} \newtheorem{Asm}[Def]{Assumption}
\newtheorem{Ex}[Def]{Example}

\def\be{\begin{equation}} \def\ee{\end{equation}}

\DeclareMathOperator*{\argmin}{arg\,min}
\DeclareMathOperator*{\argmax}{arg\,max}
\newcommand{\one}{\mathbf{1}}

\usepackage{booktabs,array,fancyhdr}

\usepackage[normalem]{ulem}
\usetikzlibrary{arrows.meta,positioning,calc}
\usepackage{enumitem}
\setlist{nosep}
\setlist[description]{leftmargin=2.8em,labelwidth=2.3em,labelsep=0.5em}
\allowdisplaybreaks[1]

\title{Convergence of Stationary Markov Perfect Equilibria\\
in Finite-State Ergodic Games}
\author{Asaf Cohen\thanks{Department of Mathematics, University of Michigan,
Ann Arbor, MI 48109, USA.
Email: \href{mailto:asafc@umich.edu}{\texttt{asafc@umich.edu}}.}
\and Felix H\"ofer\thanks{Booth School of Business, The University of Chicago, Chicago, IL 60637, USA.
Email: \href{mailto:felix.hoefer@chicagobooth.edu}{\texttt{felix.hoefer@chicagobooth.edu}}.}}
\date{\today}

\begin{document}
\maketitle

\begin{abstract}
\noindent
We study the convergence problem in finite-state ergodic mean-field games.
Under the Lasry--Lions monotonicity condition, we prove that symmetric
stationary Markov perfect equilibria converge to the unique stationary
mean-field equilibrium. Although finite-player equilibria need not be unique, we establish
a convergence rate of $O(n^{-1/2})$ for both the stationary
empirical distribution and the long-run average cost, uniformly over
all such equilibria, where $n$ is the number of players.
We show by example that both rates are sharp under our assumptions.
Our proof is probabilistic and does not rely on the master equation.
\end{abstract}

{\small

}

\section{Introduction}\label{sec:introduction}
Mean-field games model strategic interactions among large populations
of non-cooperative decision makers. The theory was initiated independently by
\citet{Lasry2006,Lasry2007} and \citet{Huang2006}. For comprehensive
treatments of the theory and applications we refer to the monographs by
\citet{car-del2018a,car-del2018b} and \citet{basar2026a,basar2026b}.

It is classical that mean-field equilibria can be used to construct approximate Nash equilibria for finite-player games {with a large number of players}. The converse question, known as the \emph{convergence problem}, is whether exact Nash equilibria {approximate} mean-field equilibria as the number of players grows. We address this problem in an ergodic setting and consider \emph{Markov perfect equilibria (MPE)}, also sometimes known as \emph{closed-loop equilibria}, as the equilibrium concept for the finite-player problem. We refer to \citet{hofer2026markov} for a detailed discussion of this equilibrium {notion.}
More precisely, we study the large-population limit of exact symmetric stationary MPE in finite-state, continuous-time games with separable running costs which are Lasry--Lions monotone. Each player observes the states of other players and chooses transition rates to minimize a long-run average cost. Due to the assumed Lasry--Lions monotonicity, there is exactly one mean-field equilibrium.
At the finite-player level, however, monotonicity does not ensure uniqueness: Section~\ref{sec:nonuniqueness} presents a simple example with at least three symmetric stationary Markov perfect equilibria, even under a strongly monotone coupling. Using probabilistic methods, we establish the convergence of \emph{any} sequence of symmetric stationary MPE of the finite-player game to the unique mean-field equilibrium.

For finite-state ergodic games---the focus of this work---\citet{coh-zel2022} establish
well-posedness of the stationary mean-field system and the ergodic
master equation under Lasry--Lions monotonicity.
\citet{coh-zel2024} use this to construct approximate Nash equilibria. Under exponential stability, \citet{coh-huf2026} establish
uniform-in-time weak error bounds of order $n^{-1}$ for interacting
jump processes. These results leave open the convergence problem for ergodic mean-field games, i.e.~whether every sequence of exact equilibria converges. This is the focus of the present manuscript.

The convergence problem in mean-field games has been studied extensively for finite-horizon
games under various information structures. A fundamental distinction
arises between open-loop and closed-loop Nash equilibria. While in problems with a single decision maker, open-loop and closed-loop formulations often yield the same value, it is well known that in differential games with many interacting players, they lead to different notions of equilibria.
For diffusion games, \citet{Fischer2017} and \citet{Lacker2015general}
study the convergence of approximate Nash equilibria in open-loop
strategies. While \citet{Fischer2017} identifies deterministic limits
of the empirical measure flows as mean-field equilibria,
\citet{Lacker2015general} also allows for random limits, which he
characterizes in terms of weak mean-field equilibria.
The convergence problem for closed-loop strategies was subsequently
addressed by \citet{Lacker2020closed}, both for Markovian strategies,
which depend only on time and the current joint state, and for
strategies that depend on the entire state history.
\citet{lac-fle} extend these results to games with common noise.
For Markov perfect equilibria, an alternative approach to the
convergence problem relies on the \emph{master equation}, also known
as the \emph{Nash--Lasry--Lions equation}. Under the Lasry--Lions
monotonicity condition, \citet{CardaliaguetDelarueLasryLions}
establish quantitative convergence rates for diffusion games.
Analogous results for finite-state games are obtained by
\citet{bay-coh2017} and \citet{cec-pel2019}. In these works,
monotonicity plays a key role in establishing the existence of a
sufficiently regular solution to the master equation. For finite-state
games with Wright--Fisher common noise,
\citet{bay-cec-coh-del2021, bay-cec-coh-del-arxiv} establish
well-posedness of the master equation and quantitative convergence
results without imposing monotonicity.

The convergence problem becomes considerably more delicate when
passing from finite-horizon games to games with long-run average, also known as \emph{ergodic}, costs. For ergodic diffusion games in which each player observes only her own state, an early convergence theorem is due to \citet{Lasry2006,Lasry2007}. With controls adapted to each player's own driving noise, \citet{ara-bis-car2017} show that limit points of equilibrium costs, relative values, and invariant laws solve the stationary mean-field system.
The convergence results for history-dependent
closed-loop strategies do not extend to the ergodic setting in
general. Indeed, \citet{car-rai-2020} construct an ergodic diffusion
game in which the costs of symmetric approximate Nash equilibria
can converge to any value in a nontrivial interval, despite
uniqueness of the stationary mean-field equilibrium. Their
construction relies on the ability of players to monitor how much time other players spend
in different regions and to punish deviations from a
prescribed behavior. Such a punishment mechanism is absent from
the limiting mean-field game. The convergence problem for ergodic diffusion games in open-loop
strategies was recently studied by \citet{tangpi-zhang}.
Under displacement monotonicity, Tangpi and Zhang establish quantitative
convergence results using an ergodic stochastic maximum principle. For strongly displacement-monotone linear-quadratic games, \citet{redaelli2026longtime} obtains uniform-in-time large-population estimates and derives the ergodic Nash system by letting the horizon grow. By contrast, our focus is on Markovian closed-loop strategies in a finite-state setting. Here, players can react to changes in the current state
of the system but cannot condition their actions on its history.
\citet{car-rai-2020} explicitly left open the convergence of the
corresponding ergodic Nash system and observed that the
finite-horizon master equation approach does not carry over
directly. In this paper, we address the corresponding convergence
problem for finite-state games.

\subsection{Main result}

In the present ergodic setting, it is natural to compare the behavior of
the finite-player game under its invariant equilibrium distribution with the
stationary mean-field equilibrium. More specifically, we are interested
in how closely the empirical distribution, the players' transition
rates, and their long-run average costs in equilibrium approximate their mean-field
counterparts as the number of players grows. Our main result,
Theorem~\ref{thm:main}, provides quantitative convergence estimates
for all three quantities, uniformly over all symmetric stationary MPE.

To state our convergence result, let $\bar m$ denote the stationary
mean-field distribution, $\bar a_x$ the optimal vector of
transition rates out of a state $x$, and $\bar\rho$ the typical
player's long-run average cost. For any symmetric stationary MPE of the $n$-player game, let $\rho^n$ denote the players'
common long-run average cost and $\pi^n$ the invariant law of the
joint state of all players. We write $M^n$ for the empirical distribution of the players'
states and $\alpha_x^n(M^n)$ for the vector of transition rates used
by players in state $x$. In Theorem~\ref{thm:main}, we show that there exists a constant $C>0$, independent of $n$ and the choice of the MPE, such that
\begin{equation}\label{eq:intro-rates}
\E_{\pi^n}\Big[
|M^n-\bar m|^2+
\sum_{x}M_x^n
|\alpha_x^n(M^n)-\bar a_x|^2
\Big]
^{1/2}
+|\rho^n-\bar\rho|
\le \frac{C}{\sqrt n},\qquad \forall n\ge2.
\end{equation}
Furthermore, the convergence rates for the empirical distribution and the
long-run average cost are sharp as shown in Proposition~\ref{prop:sharpness} below.

\subsection{Proof technique}\label{ssec:intro-proof-technique}

In contrast to the master-equation approaches of
\citet{bay-coh2017,cec-pel2019,CardaliaguetDelarueLasryLions}
and \citet{del-lac-ram2019}, our proof does not rely on the master
equation. Instead, we compare symmetric stationary
MPE of the finite-player game directly with the stationary
mean-field equilibrium. 

Uniqueness of the mean-field equilibrium alone, however, does not ensure convergence. In the
example of \citet{car-rai-2020}, players use past observations
to punish deviations and sustain equilibrium costs that differ
from the mean-field cost. While the
Markovian structure of our strategies rules out their particular
punishment mechanism, players still react to changes in the
{current empirical distribution}. In particular, even in a large
population, the deviation of a single player may
substantially affect the transition rates of all other players,
as we impose no regularity assumptions on the dependence of
these rates on the empirical distribution. A further difficulty
is that the finite-player game may admit multiple symmetric
stationary MPE, and our estimates must hold uniformly over
all of them.

The main idea is to construct a Lyapunov function of the empirical
distribution that tends to decrease whenever the empirical
distribution or the transition rates are far from their mean-field
counterparts. Since the average drift of any function is zero at
stationarity, a sufficiently strong bound on this decrease allows
us to control the two squared errors inside the expectation in \eqref{eq:intro-rates}.
To this end, we first construct a function $\Psi^n$ that combines the
deviation of the empirical distribution from $\bar m$ with
the players' relative values. Its drift has the desired form
except for an additional term that depends on how much the
average relative value $\bar v^n$ changes when a single player
changes state. At this point, we have no control over the size
of these changes.

To overcome this difficulty, we introduce two exponential
functions $Z_+^n$ and $Z_-^n$. Both exponents contain the same
negative multiple of $\Psi^n$, but $\bar v^n$ enters with
opposite signs. When computing the drift of $Z_\pm^n$, the convexity of
the exponential yields an additional nonnegative term for
each possible change in the empirical distribution.
By including $\bar v^n$ in the exponent and choosing the
coefficients appropriately, we ensure that these terms offset
the error in the drift of $\Psi^n$.

The reason for introducing two such functions is that the
difference between the finite-player and mean-field average
costs enters their drifts with opposite signs. Applying the
maximum principle to the expected values of $Z_+^n$ and
$Z_-^n$ yields an upper and a lower
bound on this difference, respectively.

The preceding arguments yield drift estimates in which the two squared errors inside the expectation in
\eqref{eq:intro-rates} are multiplied by $Z_\pm^n$.
To bound the errors themselves, we therefore need to
show that $Z_\pm^n$ is uniformly bounded away from zero. The key observation is that
the preceding argument identifies two empirical distributions
near $\bar m$ at which $\bar v^n$ is close to its maximum and
minimum, respectively. It therefore suffices to compare the
values of $\bar v^n$ near $\bar m$ to bound its variation
over all empirical distributions. A second application of
the maximum principle yields this comparison and, in turn,
the desired lower bound on $Z_\pm^n$.

Together, these estimates show that $1-Z_\pm^n$ has the
desired Lyapunov property away from the boundary of the
simplex. Since the probability of being near the boundary
is exponentially small in $n$ under the invariant law,
averaging the drift estimate yields the claimed convergence
rates.

\paragraph{Organization.}
Section~\ref{sec:model} presents  our model and our main results, and
Section~\ref{sec:nonuniqueness} demonstrates the nonuniqueness of finite-player equilibria.
Section~\ref{sec:overview} gives a detailed outline of our proof.
Section~\ref{sec:auxiliary} establishes the estimates on costs and
relative values and constructs an auxiliary function used in the proof.
Section~\ref{sec:quantitative-proofs} contains the proofs of our main results.
Section~\ref{sec:outlook} outlines questions for future research, and
Appendix~\ref{app:existence} collects proofs of auxiliary results.

\section{Model and main results}\label{sec:model}
In this section, we introduce the finite-player and mean-field games
and present our main convergence result. We first establish some notation
in Section~\ref{ssec:notation} and state our assumptions on the
coefficients in Section~\ref{ssec:coefficient-assumptions}.
Section~\ref{ssec:finite-player} describes the finite-player game
and the Nash system characterizing symmetric stationary Nash equilibria.
We then formulate the stationary mean-field game in
Section~\ref{ssec:stationary-mfg} and state our main theorem in Section~\ref{ssec:main-result}.

\subsection{Notation}\label{ssec:notation}

For an integer $k\ge1$, write $[k]:=\{1,\ldots,k\}$. Fix a number of states $d\ge2$. We use $i,j$ for player indices and $x,y,z$ for state indices. Set
$$
\cP:=\Big\{m\in[0,1]^d:\sum_{x=1}^dm_x=1\Big\},\qquad
{\cP^k:=\{m\in\cP:km\in\Z^d\},\qquad k\ge1.}
$$
We write $e_x$ for the $x$th canonical basis vector.  Probability vectors are treated as row vectors when multiplied with transition rate matrices. At state $x\in[d]$, a rate vector $a_x=(a_{xz})_{z\ne x}$ specifies the jump rates to the other states. Whenever a family of rate vectors is viewed as a full rate matrix, its diagonal entries are chosen so that each row sums to zero. We use $|\cdot|$ for the Euclidean norm and $q\cdot r$ for the Euclidean inner product. For a real-valued function $\varphi$ on a nonempty finite set $S$, write
$$
\|\varphi\|_\infty:=\max_{s\in S}|\varphi(s)|,\qquad
\operatorname{osc}(\varphi):=\max_{s\in S}\varphi(s)-\min_{s\in S}\varphi(s).
$$
For a differentiable function $U:O\to\R$, where $O\subset\R^d$ is open, and a vector $v\in\R^d$, we write
$$
\mathrm{D}U(z)[v]:=\left.\frac{\d}{\dt}U(z+tv)\right|_{t=0}
=\nabla U(z)\cdot v
$$
for the directional derivative of $U$ in direction $v$ at a point $z\in O$.
For $\boldsymbol{x}=(x_1,\ldots,x_n)\in[d]^n$, $n\ge2$, define the empirical distributions $m^n:[d]^n\to\cP^n$ and $\mu^{n,-i}:[d]^n\to\cP^{n-1}$ of all players and of the players other than $i$, respectively, by
\be\label{eq:notation-empirical-dist}
m^n(\boldsymbol{x}):=\frac1n\sum_{i=1}^n e_{x_i},\qquad
\mu^{n,-i}(\boldsymbol{x}):=\frac{1}{n-1} (nm^n(\boldsymbol{x})-e_{x_i}).
\ee

A function on $[d]^n$ is called \emph{empirical} if it depends only {on $\boldsymbol x\in[d]^n$ through $m^n(\boldsymbol{x})$.} These are exactly the functions invariant under player permutations. For a player $i$ and a state $z\in[d]$, we let $(\boldsymbol{x}^{-i};z)\in[d]^n$ denote the vector where $x_i$ is replaced by $z$. For $v:[d]^n\to\R$ and $u\in\R^d$, define the difference vectors
$$
\Delta^iv(\boldsymbol{x})
:=\big(v((\boldsymbol{x}^{-i};z))-v(\boldsymbol{x})\big)_{z\ne x_i},
\qquad \Delta_xu:=(u_z-u_x)_{z\ne x}.
$$

\subsection{Assumptions}\label{ssec:coefficient-assumptions}

At state $x$, an \emph{action} $a=(a_z)_{z\ne x}$ specifies the jump rates to the states $z\ne x$. The set of admissible actions is
\begin{equation}\label{eq:control-set-a}
A_x:=\left\{(a_z)_{z\ne x}:a_z\in[a_l,a_u],\ {\forall z\neq x }\right\},
\end{equation}
{for some $0<a_l<a_u<\infty$.}
The index $x$ records the omitted coordinate.
The \emph{running cost} is the sum of an \emph{action cost} $f$ and a \emph{coupling} $F$, where 
$$
f(x,\cdot):A_x\to\R, \quad x\in[d],\qquad \text{and}\quad \qquad F:[d]\times\cP\to\R.
$$
We set $F(m):=(F(x,m))_{x\in[d]}$ and define a \emph{Hamiltonian} by
$$
h(x,p):=\min_{a\in A_x}\{f(x,a)+a\cdot p\},\qquad  (x,p)\in[d]\times\R^{d-1}.
$$

We make the following standing assumption throughout this manuscript.

\begin{Asm}\label{asm}
For all $(x,p,m,\nu)\in[d]\times \R^{d-1}\times {\cP\times\cP}$, the following hold:
\begin{enumerate}[label=$(A_{\arabic*})$]
\item\label{asm:rate-bounds} $0<a_l<a_u<\infty$;
\item\label{asm:action-cost} $f$ is measurable,
and the minimum defining $h(x,p)$ is attained;
\item\label{asm:lipschitz} Each $F(x,\cdot)$ is Lipschitz on $\cP$.
\item\label{asm:monotonicity} $(m-\nu)\cdot(F(m)-F(\nu))\ge0$;
\item\label{asm:hamiltonian} $h(x,\cdot)\in C_{\rm loc}^{1,1}(\R^{d-1})$ and
$\mathrm{D}_p h(x,p)\in(a_l,a_u)^{d-1}$.
\end{enumerate}
\end{Asm}

Assumption~\ref{asm:monotonicity} is also known as \emph{Lasry--Lions monotonicity} of the coupling $F$. For \ref{asm:hamiltonian}, we recall that $h(x,\cdot)\in C^{1,1}_{\rm loc}$ means that $h(x,\cdot)$ admits a gradient $\mathrm{D}_p h(x,\cdot)$ which is locally Lipschitz on $\R^{d-1}$.
Note that assumptions~\ref{asm:action-cost} and~\ref{asm:hamiltonian} {imply} that the minimizer in the definition of $h(x,\cdot)$ is unique and equal to $\mathrm{D}_p h(x,p)$. We set
\begin{equation}
\widehat a(x,p):=\mathrm{D}_p h(x,p)
=\argmin_{a\in A_x}\{f(x,a)+a\cdot p\},\qquad (x,p)\in[d]\times \R^{d-1}.
\end{equation}

\begin{Rmk}
{\rm
As in \citet[Section~2.2]{coh-zel2022}, we assume that the transition rates are uniformly bounded above and away from zero and that the coupling satisfies Lasry--Lions monotonicity. However, our regularity and curvature assumptions are weaker. For the coupling $F$, \ref{asm:lipschitz} requires only Lipschitz continuity, whereas their assumptions require continuous differentiability with a Lipschitz derivative. For the Hamiltonian $h$, we require only $C^{1,1}_{\mathrm{loc}}$ regularity, without assuming classical second derivatives or strict concavity.

The second part of \ref{asm:hamiltonian} requires that, for every
$p\in\R^{d-1}$, the optimal transition rates lie strictly
between $a_l$ and $a_u$. We do not require these rates to be
uniformly bounded away from the endpoints. To illustrate the role of this assumption, consider a game
with two states. Suppose we wish to perturb the mean-field
equilibrium rates so as to increase the stationary mass of
state~$2$. This can be achieved by increasing the transition
rate from state~$1$ to state~$2$ or decreasing the rate in
the opposite direction. If the former were already at its
upper bound and the latter at its lower bound, neither
perturbation would be admissible. Condition~\ref{asm:hamiltonian} rules this out. Since there are only finitely many transition rates at a stationary mean-field equilibrium,
sufficiently small perturbations of these rates in either
direction are admissible.  We use such perturbations in  Lemma~\ref{lem:local-comparison} below. 
}
\end{Rmk}

\begin{Ex}\label{ex:entropy}
A natural example combines an entropy cost for the transition rates
with a linear congestion cost.
Fix $\beta>0$ and $\kappa\ge0$, and set $\Delta a:=a_u-a_l$.
For $a\in A_x$, define
\begin{align*}
f(x,a):=\beta\sum_{z\ne x}
[s_z\log s_z+(1-s_z)\log(1-s_z)],
\qquad s_z:=\frac{a_z-a_l}{\Delta a},\qquad 
F(x,m):=\kappa m_x,
\end{align*}
with the convention $0\log0=0$. Note that $f$ is proportional to the sum of the negative binary
entropies of the rescaled transition rates $s_z$. Related entropy costs are studied
by \citet{coh-pri2026}.

It is easy to see that Assumption~\ref{asm} holds for every $\beta>0$ and $\kappa\ge0$ for these coefficients. Indeed, the function $f(x,\cdot)$ is continuous and strictly convex on $A_x$. A direct calculation yields
$$
h(x,p)=\sum_{z\ne x}
\big[a_lp_z-\beta\log\big(1+e^{-\Delta a p_z/\beta}\big)\big],\qquad 
\widehat a_z(x,p)=a_l+\frac{\Delta a}{1+e^{\Delta a p_z/\beta}},
\qquad z\ne x.
$$
In particular, $h(x,\cdot)$ is smooth and the minimizing transition
rates lie strictly between $a_l$ and $a_u$ for every $p$.
Finally, the coupling $F$ is Lipschitz and Lasry--Lions monotone.
\end{Ex}

\subsection{Finite-player problem}\label{ssec:finite-player}

We continue to introduce the finite-player game. Fix a number of players $n\ge2$. Players control the transition rates of their own state process. Specifically, player $i\in[n]$ uses a \emph{Markov strategy}
$$
\alpha^{n,i}:[0,\infty)\times [d]^n\longrightarrow \R^{d-1},
$$
which is a measurable map
such that $\alpha^{n,i}(t,\boldsymbol{x})\in A_{x_i}$ for every $(t,\boldsymbol{x})\in[0,\infty)\times[d]^n$. A Markov strategy $\alpha^{n,i}$ is called \emph{stationary} if it is independent of time. A \emph{strategy profile} refers to a collection of Markov strategies $\alpha^n=(\alpha^{n,i})_{i=1}^n$ for each player $i=1,\ldots,n$.
For a strategy profile $\alpha^n=(\alpha^{n,1},\ldots,\alpha^{n,n})$, we let $\boldsymbol X^n = ( X_t^{n,1},\ldots,X^{n,n}_t)_{t\ge0}$ be the time-inhomogeneous Markov chain whose generator acts on functions $v:[d]^n\to\R$ via
\begin{equation}\label{eq:general-generator}
(L_t^{n,\alpha^n}v)(\boldsymbol{x})
:=\sum_{i=1}^n\sum_{z\ne x_i}\alpha_z^{n,i}(t,\boldsymbol{x})
[v((\boldsymbol{x}^{-i};z))-v(\boldsymbol{x})],\qquad \boldsymbol x\in [d]^n.
\end{equation}
For a stationary strategy profile $\alpha^n$, we omit the time index $t$ and simply write $L^{n,\alpha^n}$.
Given a strategy profile $\alpha^n$, the \emph{cost of player $i$} is the function $J_i^n(\cdot,\alpha^n):[d]^n\to\R\cup\{+\infty\}$ defined by
\begin{equation}\label{eq:criterion}
J_i^n(\boldsymbol{x},\alpha^n)
:=\limsup_{T\to\infty}\,\frac1T\,
\E_{\boldsymbol{x}}^{\alpha^n}\int_0^T
\big[f(X_t^{n,i},\alpha^{n,i}(t,\boldsymbol X_t^n))
+F(X_t^{n,i},\mu^{n,-i}(\boldsymbol X_t^n))\big]\,\dt.
\end{equation}
Here, the notation $\E_{\boldsymbol{x}}^{\alpha^n}$ means that the process $\boldsymbol{X}^n$ is started in $\boldsymbol{X}^n_0=\boldsymbol{x}$ and evolves according to the generator \eqref{eq:general-generator}.
For any stationary strategy profile $\alpha^n$, the strict positivity
of the transition rates makes the Markov chain $\boldsymbol{X}^n$
irreducible. It therefore admits a unique invariant law
\begin{equation}
\pi^n:=\pi^{n,\alpha^n} \ \text{on} \ [d]^n,
\end{equation}
whose dependence on $\alpha^n$ we suppress when the strategy profile is clear. In particular, player $i$'s cost $J^n_i(\boldsymbol{x},\alpha^n)$ in \eqref{eq:criterion} is independent of the initial joint state $\boldsymbol{x}$. 

\begin{Def}[Nash equilibria]\label{def:nash}
A stationary strategy profile $\alpha^n=(\alpha^{n,i})_{i=1}^n$ is a \emph{stationary Nash equilibrium} if, for every player $i\in[n]$,
initial joint state $\boldsymbol{x}\in[d]^n$, and possibly time-dependent Markov strategy $\beta^{n,i}$,
$$
J_i^n(\boldsymbol{x},\alpha^n)
\le J_i^n(\boldsymbol{x},(\alpha^{n,-i};\beta^{n,i})).
$$
A stationary Nash equilibrium $\alpha^n$ is \emph{symmetric} if, for every permutation $\sigma:[n]\to[n]$, every joint state $\boldsymbol{x}\in[d]^n$, and every player $i\in[n]$,
$$
\alpha^{n,\sigma(i)}(\sigma\boldsymbol{x})=\alpha^{n,i}(\boldsymbol{x}),
$$
where the relabeled joint state $\sigma\boldsymbol{x}$ is defined by $(\sigma\boldsymbol{x})_{\sigma(j)}=x_j$.
The set  of
symmetric stationary Nash equilibria is denoted by $\mathfrak{E}_n$.
\end{Def}

We emphasize that these equilibria are stationary Markov perfect equilibria for the
ergodic average-cost criterion, see \citet{hofer2026markov}. We use the shorter term
\emph{stationary (Nash) equilibria} throughout.
For a symmetric stationary profile $\alpha^n$, all players have
the same long-run average cost, independently of the initial
joint state. Indeed, positivity of the transition rates makes
the joint-state chain irreducible, so each player's average cost
is independent of the initial state. Symmetry gives
$$
J_{\sigma(i)}^n(\sigma\boldsymbol{x},\alpha^n)
=J_i^n(\boldsymbol{x},\alpha^n)
$$
for every permutation $\sigma$. Independence of the initial
state therefore implies
$$
J_i^n(\boldsymbol{x},\alpha^n)
=J_j^n(\boldsymbol{x},\alpha^n),
\qquad i,j\in[n].
$$
For any equilibrium $\alpha^n\in\mathfrak{E}_n$, we define the \emph{equilibrium average cost} $\rho^{n,\alpha^n}$ by
$$
\rho^{n,\alpha^n}:=J_i^n(\boldsymbol{x},\alpha^n),\qquad \text{for any} \ \boldsymbol x \in [d]^n \ \text{and} \ i\in[n].
$$

The next proposition characterizes symmetric stationary Nash equilibria in terms of solutions to the following normalized \emph{$n$-player Nash system}
\begin{equation}\label{eq:nash}
\left\{
\begin{aligned}
\rho^n&=(L^{n,\alpha^n} v^{n,i})(\boldsymbol{x})
+f\big(x_i,\alpha^{n,i}(\boldsymbol{x})\big)
+F\big(x_i,\mu^{n,-i}(\boldsymbol{x})\big),\\
\alpha^{n,i}(\boldsymbol{x}) &=\widehat a(x_i,\Delta^iv^{n,i}(\boldsymbol{x})),\\
0&=v^{n,i}(1,\ldots,1),
\end{aligned}
\right.
\end{equation}
for every $i\in[n]$ and $\boldsymbol{x}\in[d]^n$. Here, $v^{n,i}:[d]^n\to\R$ denotes player $i$'s relative value.

Before stating this result, for a stationary profile $\alpha^n$, define $\ell^{n,i}:[d]^n\to\R$ by
\begin{equation}\label{eq:running-cost}
\ell^{n,i}(\boldsymbol{x}):=f\big(x_i,\alpha^{n,i}(\boldsymbol{x})\big)+F\big(x_i,\mu^{n,-i}(\boldsymbol{x})\big),\qquad \boldsymbol{x}\in[d]^n.
\end{equation}

\begin{Prop}[Symmetric stationary Nash equilibria]\label{prop:nash}
For every $n\ge2$, the set $\mathfrak{E}_n$ is nonempty and consists
of all symmetric stationary profiles $\alpha^n$ for which the Nash
system \eqref{eq:nash} admits a solution $(\rho^n,(v^{n,i})_{i=1}^n)$.
For each such profile $\alpha^n$, the solution is unique and satisfies
\begin{equation}\label{eq:nash-fixed-n-bound}
\rho^n=\rho^{n,\alpha^n}=\E_{\pi^n}\ell^{n,i},\qquad
|\rho^n|\le C,\qquad
\max_i\|v^{n,i}\|_\infty\le C_n,
\end{equation}
for constants $C$ and $C_n$ independent of $\alpha^n$.
Moreover, the relative values are permutation equivariant, meaning that relabeling the players relabels their relative values in the same way, and admit
the representation
$$
v^{n,i}(\boldsymbol{x})
=v_{x_i}^n(m^n(\boldsymbol{x})),
\qquad i\in[n],\, \boldsymbol{x}\in[d]^n,
$$
for some functions $v_x^n:\{m\in\cP^n:m_x>0\}\to\R$, $x\in[d]$.
\end{Prop}

The fact that $\mathfrak{E}_n$ is non-empty follows from standard arguments using Brouwer's fixed point theorem, see for example \citet{Gomes2013}, \citet{coh-zel2022}, or \citet{hofer2026markov} for related settings.
For completeness, we provide the details in Appendix~\ref{app:existence} under our set of assumptions.

\subsection{Stationary mean-field equilibrium}\label{ssec:stationary-mfg}

\begin{Def}
A \emph{normalized stationary mean-field equilibrium} is a triple
$(\bar\rho,\bar u,\bar m)\in\R\times\R^d\times\cP$ such that, with
$$
\bar a_x:=\widehat a(x,\Delta_x\bar u),\qquad x\in[d],
$$
the following equations hold for every $x\in[d]$:
\begin{equation}\label{eq:mfg}
\left\{
\begin{aligned}
\bar\rho &= h(x,\Delta_x\bar u)+F(x,\bar m),\\
0 &= \sum_{y\ne x}\big(\bar m_y\,\bar a_{yx}
   -\bar m_x\,\bar a_{xy}\big),\\
0&=\bar u_1.
\end{aligned}
\right.
\end{equation}
\end{Def}

The vector $\bar u$ is the \emph{relative mean-field value}. Without the normalization, it is determined only up to an additive constant. The scalar $\bar\rho$ is the \emph{long-run average cost}.

\begin{Prop}[Normalized stationary mean-field equilibrium]\label{prop:mfg}
The system \eqref{eq:mfg} has a unique solution $(\bar \rho,\bar u,\bar m)$.
Furthermore, $\bar m_x>0$ for every $x\in[d]$.
\end{Prop}
This proposition extends \citet[Proposition~2.1(ii)]{coh-zel2022} under Assumption~\ref{asm}. We note that uniqueness uses the Lasry--Lions monotonicity assumption.  For completeness, we present the proof in Appendix~\ref{app:existence}.

\subsection{Main result}\label{ssec:main-result}

In this section, we let a sequence of symmetric stationary Nash equilibria
\mbox{$\alpha^n\in\mathfrak{E}_n$} be given. Such a sequence exists by Proposition~\ref{prop:nash}. Write $\pi^n:=\pi^{n,\alpha^n}$ for the invariant law of the joint state under $\alpha^n$.
By Proposition~\ref{prop:nash}, the Nash system \eqref{eq:nash} has
a unique normalized solution $(\rho^n,(v^{n,i})_{i=1}^n)$ for this
profile, where $\rho^n=\rho^{n,\alpha^n}$ is the players' common
long-run average cost. For ease of notation, we suppress the dependence
on $\alpha^n$. Next, let $\boldsymbol X^n_t=(X^{n,1}_t,\ldots,X^{n,n}_t)\sim\pi^n$.
Using the map $m^n(\boldsymbol{x})$ defined in \eqref{eq:notation-empirical-dist}, we define the random empirical
distribution process by
$$
M^n_t:=m^n(\boldsymbol X^n_t),\qquad t\ge0.
$$
At stationarity, we write $\boldsymbol X^n$ and $M^n$ for the joint state and its empirical distribution at a fixed time.
Further, for $x\in[d]$, define the empirical rate vector $\alpha_x^n:\{m\in\cP^n:m_x>0\}\to A_x$ by
$$
\alpha_x^n(m):=\alpha^{n,i}(\boldsymbol{x}),
$$
using any joint state with $m^n(\boldsymbol{x})=m$ and any player $i$ with $x_i=x$. For $m_x=0$, we may fix any rate vector in $A_x$ as $\alpha_x^n(m)$. We also use $\alpha^n:\cP^n\to\R^{d\times d}$ to denote the empirical rate matrix, with row $x$ having off-diagonal entries given by $\alpha_x^n(m)$ and diagonal entries $\alpha_{xx}^n(m)=-\sum_{z\ne x}\alpha_{xz}^n(m)$.

Let $(\bar\rho,\bar u,\bar m)$ be the normalized stationary mean-field equilibrium as in \eqref{eq:mfg} with corresponding control $\bar a$. We define the {\it squared control error} and the {\it combined squared error}, respectively, by
\begin{equation}\label{eq:error}
\cA^n(m):=\sum_{x}m_x|\alpha_x^n(m)-\bar a_x|^2,\qquad
\cD^n(m):=\cA^n(m)+|m-\bar m|^2,\qquad m\in\cP^n.
\end{equation}
To lighten notation, we also suppress the dependence of $\cA^n$ and $\cD^n$ on the equilibrium profile $\alpha^n$.

\begin{Thm}[Main result]\label{thm:main}
There exists $C<\infty$, depending only on the coefficients and $d$, such that, for every $n\ge2$, 
\begin{align}
{\sup_{\alpha^n\in\mathfrak{E}_n}}\E_{\pi^n}{[\cD^n(M^n)]}&\le C/n,\label{eq:main-discrepancy}\\
{\sup_{\alpha^n\in\mathfrak{E}_n}}{\big(}\E_{\pi^n}{[|M^n-\bar m|]}+|\rho^n-\bar\rho|{\big)}&\le C/\sqrt n,\label{eq:main-population-cost}\\
{\sup_{\alpha^n\in\mathfrak{E}_n}}{\max_{1\le i\le n}\operatorname{osc}(v^{n,i})}&\le C\sqrt n.\label{eq:main-oscillation}
\end{align}
\end{Thm}

\begin{Rmk}\label{rem:main-scope}
{\rm Theorem~\ref{thm:main} applies to every sequence of symmetric stationary Nash equilibria $(\alpha^n)_{n\ge2}$. We neither use nor claim the uniqueness of finite-player equilibria. In fact, Proposition~\ref{prop:two-player-nonuniqueness} provides a two-player game which admits at least three symmetric stationary Nash equilibria.}
\end{Rmk}

The next proposition shows that the convergence rates in \eqref{eq:main-discrepancy} and \eqref{eq:main-population-cost} are sharp.

\begin{Prop}[Sharpness]\label{prop:sharpness}There exist coefficients $f$ and $F$ satisfying Assumption~\ref{asm}
and a constant $\kappa>0$ with the following property.
For every $n\ge2$, the game admits an equilibrium
$\widetilde\alpha^n\in\mathfrak{E}_n$ with invariant law
$\widetilde\pi^n:=\pi^{n,\tilde\alpha^n}$. The corresponding empirical distribution
$\widetilde M^n$ and average cost $\widetilde\rho^n$ satisfy
$$
\E_{\tilde \pi^n}[|\widetilde M^n-\bar m|^2]=\frac{1}{2n},
\qquad
\E_{\tilde \pi^n}[|\widetilde M^n-\bar m|]\ge\frac{1}{\sqrt{6n}},
\qquad
|\widetilde \rho^n-\bar\rho|\ge\frac{\kappa}{2\sqrt{3(n-1)}}.
$$
\end{Prop}

We conclude this section with two consequences of Theorem~\ref{thm:main}. Recall that
$\boldsymbol X^n=(X^{n,1},\ldots,X^{n,n})\sim\pi^{n,\alpha^n}$, and denote by $\pi_k^{n,\alpha^n}$ the joint distribution of
$(X^{n,1},\ldots,X^{n,k})$, $k\le n$.

Define the \emph{average relative value} by
\begin{align}\label{eq:average-relative-value}
\bar v^n:=\frac1n\sum_i v^{n,i}.
\end{align}
The bar in $\bar v^n$ denotes the player average while  barred quantities without the superscript $n$ belong to the stationary mean-field equilibrium.
Equivariance of the relative values makes $\bar v^n$ empirical. We use the same symbol for its representation $\bar v^n:\cP^n\to\R$, characterized by $\bar v^n(m^n(\boldsymbol{x}))=n^{-1}\sum_i v^{n,i}(\boldsymbol{x})$ for $\boldsymbol{x}\in[d]^n$.

\begin{Cor}[Convergence of relative values]\label{cor:relative-values}
Under the assumptions of Theorem~\ref{thm:main}, there exists $C>0$ such that the centered relative values satisfy
\begin{equation}\label{eq:relative-bias-rate}
\E_{\pi^n}\Big[
\frac1n\sum_{i=1}^n
\left|
v^{n,i}(\boldsymbol X^n)-\bar v^n(M^n)
-(\bar u_{X^{n,i}}-M^n\cdot\bar u)
\right|^2
\Big]\le\frac Cn.
\end{equation}
Moreover, for any players $i,j\in[n]$,
\begin{equation}\label{eq:pairwise-relative-value-rate}
\E_{\pi^n}\big[
|
(v^{n,i}(\boldsymbol X^n)-v^{n,j}(\boldsymbol X^n))
-(\bar u_{X^{n,i}}-\bar u_{X^{n,j}})
|^2
\big]\le\frac Cn.
\end{equation}
\end{Cor}

\begin{Cor}[Stationary propagation of chaos]\label{cor:stationary-chaos}
Under the assumptions of Theorem~\ref{thm:main}, there exists $C>0$ such that, for every $1\le k\le n$,
\begin{equation}\label{eq:stationary-chaos}
\sup_{\alpha^n\in\mathfrak{E}_n}
\|\pi_k^{n,\alpha^n}-\bar m^{\otimes k}\|_{\mathrm{TV}}
\le \frac{Ck}{\sqrt n}+\frac{k(k-1)}{2n},
\end{equation}
where
$\|\mu-\nu\|_{\mathrm{TV}}:=\sup_E|\mu(E)-\nu(E)|$
denotes the total variation distance.
\end{Cor}

\subsection{Quantitative estimates for the Nash system}\label{ssec:key-estimates}

In this section, we develop the estimates stated in Theorem~\ref{thm:main} in three propositions, in the order in which they will be proved. Their proofs are given in Sections~\ref{ssec:cost-proof}--\ref{ssec:stationary-proof}, using the auxiliary results of Section~\ref{sec:auxiliary} and the bounds in Lemmas~\ref{lem:selector-costs}
and~\ref{lem:reference-estimates} of Section~\ref{ssec:coeff}.
The proof of Theorem~\ref{thm:main} follows directly from these propositions and is presented at the end of this section.

\begin{Prop}\label{prop:cost-estimate}
There is $C<\infty$ such that, for sufficiently large $n$ and every $\alpha^n\in\mathfrak{E}_n$,
\be\label{eq:cost-estimate}
|\rho^n-\bar\rho|\le\frac C{\sqrt n}.
\ee
\end{Prop}

\begin{Prop}
\label{prop:oscillation-estimate}
There is $C<\infty$ such that, for sufficiently large $n$ and every $\alpha^n\in\mathfrak{E}_n$,
$$
\operatorname{osc}(\bar v^n)+\max_{1\le i\le n}\operatorname{osc}(v^{n,i})
\le C\sqrt n.
$$
\end{Prop}

The proof of Proposition~\ref{prop:oscillation-estimate} is presented in
Section~\ref{ssec:oscillation-proof}.

\begin{Prop}\label{prop:stationary-estimate}
There is $C<\infty$ such that, for every sufficiently large $n$ and every $\alpha^n\in\mathfrak{E}_n$,
$$
\E_{\pi^n}[\cD^n(M^n)]\le\frac Cn.
$$
\end{Prop}

The proof of Proposition~\ref{prop:stationary-estimate} is given in Section~\ref{ssec:stationary-proof}.  The preceding three propositions imply the main theorem as follows.

\begin{proof}[Proof of Theorem~\ref{thm:main}]
Choose an integer $n_0\ge2$ such that
Propositions~\ref{prop:cost-estimate},
\ref{prop:oscillation-estimate}, and~\ref{prop:stationary-estimate}
hold for $n\ge n_0$. Choose $C_0<\infty$ larger than the constants
in these three propositions.
Then, for every $n\ge n_0$ and every $\alpha^n\in\mathfrak{E}_n$,
$$
|\rho^n-\bar\rho|\le\frac{C_0}{\sqrt n},\qquad
\E_{\pi^n}[\cD^n(M^n)]\le\frac{C_0}{n},\qquad
\max_{1\le i\le n}\operatorname{osc}(v^{n,i})
\le C_0\sqrt n.
$$
Using  the definition of $\cD^n$ in \eqref{eq:error} and the bounds \eqref{eq:nash-fixed-n-bound} it is easy to see that enlarging $C_0$ ensures that these bounds hold for every $n\ge2$.  Next, by \eqref{eq:error},
$\cA^n(m)\ge0$ and hence
$$
|m-\bar m|^2\le\cD^n(m).
$$
Applying Cauchy--Schwarz under the probability law $\pi^n$, we obtain
\begin{align*}
\E_{\pi^n}[|M^n-\bar m|]
&\le
\big(\E_{\pi^n}[|M^n-\bar m|^2]\big)^{1/2}\le
\big(\E_{\pi^n}[\cD^n(M^n)]\big)^{1/2}\le \frac{\sqrt{C_0}}{\sqrt n}.
\end{align*}
Combining these results shows that \eqref{eq:main-discrepancy}, \eqref{eq:main-population-cost}, and
\eqref{eq:main-oscillation} hold.
\end{proof}

\section{Finite-player nonuniqueness}\label{sec:nonuniqueness}

On a finite time horizon, the finite-player game admits a unique symmetric Markov equilibrium, see \citet{Gomes2013} and also the discussion in \citet{hofer2026markov}. Uniqueness fails when players optimize an ergodic cost, and this section presents a simple example of a two-player game which admits multiple symmetric stationary equilibria. Take $d=n=2$, $a_l=1/2$, $a_u=5/2$, and
\begin{equation}\label{eq:nonunique-costs}
f(x,a):=f_0(a):=
\begin{cases}
5(1-\sqrt{2a-1}), & 1/2\le a<1,\\
(a-1)(a+2)/2, & 1\le a\le 2,\\
2+5(1-\sqrt{5-2a}), & 2<a\le 5/2,
\end{cases}
\end{equation}
and choose
\begin{equation}\label{eq:nonunique-coupling}
F(x,m)=28m_2+4m_x.
\end{equation}

\begin{Prop}
\label{prop:two-player-nonuniqueness}
The coefficients above satisfy Assumption~\ref{asm}. In fact, the coupling $F$ is strongly Lasry--Lions monotone. Yet, the corresponding two-player game admits at least three symmetric stationary Nash equilibria. 
\end{Prop}

\begin{proof}
A direct calculation verifies that Assumptions~\ref{asm:rate-bounds}, \ref{asm:action-cost}, and~\ref{asm:hamiltonian} hold. Indeed, \ref{asm:rate-bounds} holds by construction, and~\ref{asm:action-cost} follows
from continuity of $f_0$ on the compact action interval.
To verify \ref{asm:hamiltonian}, observe that
$$
f_0''(a)=
\begin{cases}
5(2a-1)^{-3/2}, & 1/2<a<1,\\
1, & 1<a<2,\\
5(5-2a)^{-3/2}, & 2<a<5/2.
\end{cases}
$$
Hence, $f_0''\ge1$ on each smooth piece.
Moreover, its derivative has upward jumps from $-5$ to
$3/2$ at $a=1$ and from $5/2$ to $5$ at $a=2$.
Consequently, $f_0$ is $1$-strongly convex. 
Since
$$
f_0'(a)\longrightarrow-\infty
\quad\text{as }a\downarrow1/2,
\qquad
f_0'(a)\longrightarrow+\infty
\quad\text{as }a\uparrow5/2,
$$
the function $a\mapsto f_0(a)+ap$ has a unique interior
minimizer $a(p)$ for every $p\in\R$.
Since $f(x,a)=f_0(a)$, both $h(x,p)$ and $\widehat a(x,p)$ are independent of $x$. We also denote them by $h(p)$ and $a(p)$, respectively.
By strong convexity, 
$$
|a(p)-a(q)|^2
\le -(p-q)(a(p)-a(q))
\le |p-q|\,|a(p)-a(q)|,
$$
and hence $|a(p)-a(q)|\le|p-q|$.
Optimality also yields
$$
|h(x,p+t)-h(x,p)-a(p)t|
\le |a(p+t)-a(p)|\,|t|
\le t^2.
$$
Therefore $\mathrm{D}_ph(x,p)=a(p)$ is globally Lipschitz and takes
values in $(1/2,5/2)$, proving \ref{asm:hamiltonian}.
For \ref{asm:lipschitz} and~\ref{asm:monotonicity}, note that the coupling $F$ is affine and satisfies
\begin{equation}\label{eq:nonunique-monotonicity}
(m-\nu)\cdot(F(m)-F(\nu))=4|m-\nu|^2.
\end{equation}
In particular, this shows that $F$ is strongly Lasry--Lions monotone.

For the rest of the proof, we suppress the index $n=2$, so that $v^i$ and $\alpha^i$ refer to player $i$, and $\rho$ denotes the common average cost. Since there are only two states, we treat each rate vector as a scalar switching rate. 

At a joint state $(x,y)$, player 1 is in state $x$ and player 2
is in state $y$.
The equations in the Nash system \eqref{eq:nash} for player 1 become, for $x,y\in\{1,2\}$,
\begin{equation}\label{eq:nonunique-hjb}
\left\{
\begin{aligned}
\alpha^1(x,y)
&=\widehat a(x,v^1(3-x,y)-v^1(x,y)),\\
\rho
&=f_0(\alpha^1(x,y))
+\alpha^1(x,y)[v^1(3-x,y)-v^1(x,y)]\\
&\qquad+\alpha^2(x,y)[v^1(x,3-y)-v^1(x,y)]
+F(x,e_y).
\end{aligned}
\right.
\end{equation}
Note that the two differences in the brackets correspond to a jump by player 1 and a jump by player 2, respectively.

Consider the three profiles below, where $a=(77-\sqrt{3193})/18\in(1,2)$.
The entries are listed in the order $(x,y)=(1,1), (1,2), (2,1), (2,2)$:

$$
\begin{array}{c|c|c|c}
& v^1(x,y) & \alpha^1(x,y) & \rho \\ \hline
\mathrm{A}  & (0,13,-1,14) & (1,1,1,1) & 16 \\
\mathrm{B} & (0,10,-4,10) & (2,1,1,1) & 18 \\
\mathrm{C} & (0,\tfrac{27}{2}-a,-a-\tfrac12,\tfrac{44-4a}{3}) & (a,1,1,1) & \tfrac{47+2a}{3}
\end{array}
$$

Now, the subdifferentials of $f_0$ at $a=1,2$ are
$$
\partial f_0(1)=[-5,3/2],\qquad
\partial f_0(2)=[5/2,5].
$$
For A and B, direct substitution shows that
$$
v^1(x,y)-v^1(3-x,y)
\in\partial f_0(\alpha^1(x,y))
\qquad\text{for every }x,y\in\{1,2\}.
$$
Hence, each displayed $\alpha^1(x,y)$ in the table above is indeed the unique minimizer of the Hamiltonian, verifying the first equation in \eqref{eq:nonunique-hjb}. Using $f_0(1)=0$, $f_0(2)=2$, and
$(F(x,e_y))=(4,28,0,32)$, the four values of the right-hand side
of the Hamilton--Jacobi--Bellman (HJB) equation in \eqref{eq:nonunique-hjb} are
\begin{align*}
\mathrm{A}:\quad&
(12,-12,16,-16)+(4,28,0,32)=(16,16,16,16),\\
\mathrm{B}:\quad&
(14,-10,18,-14)+(4,28,0,32)=(18,18,18,18).
\end{align*}
Hence both choices satisfy player 1's HJB equation.
For C, the value difference $v^1(1,1)-v^1(2,1)=a+1/2$ equals
$f_0'(a)$, while the other three differences are
$(2a-7)/6$, $-a-1/2$, and $(7-2a)/6$, all in $\partial f_0(1)$.
This verifies the first equation in \eqref{eq:nonunique-hjb} for profile C. Subtracting $\rho$ from the four right-hand sides of the
HJB equation in \eqref{eq:nonunique-hjb} yields
$(-(9a^2-77a+76)/6,0,0,0)$, which vanishes by the choice of $a$.
Letting
$$
v^2(x,y):=v^1(y,x),\qquad
\alpha^2(x,y):=\alpha^1(y,x),
$$
shows that the same equations hold for player 2, and together with $v^1(1,1)=v^2(1,1)=0$ this yields a symmetric solution to the Nash system \eqref{eq:nash}, for each of the three profiles. The profiles
differ at $(1,1)$, so Proposition~\ref{prop:nash} shows that they
correspond to three distinct symmetric stationary Nash equilibria.
\end{proof}

\begin{Rmk}
{\rm
The nonuniqueness in the preceding example persists even
if the action cost is smooth on $(a_l,a_u)$. To see this, let $Z$
be a standard normal random variable and, for $\sigma>0$, define
$$
h_\sigma(p):=\E[h(p+\sigma Z)],\qquad
f_\sigma(b):=\sup_{p\in\R}\{h_\sigma(p)-bp\}.
$$
We first verify that $f_\sigma$ is real-valued on the
entire closed action interval $[a_l,a_u]$, as required by
our formulation of the action cost in Assumption~\ref{asm:action-cost}.
Indeed, although the optimal rates lie strictly inside this
interval, the estimates in Lemma~\ref{lem:selector-costs}
also involve the costs at its endpoints.
Since $h$ is concave, Jensen's inequality yields
$h_\sigma(p)\le h(p)$. Consequently, for every $b\in[a_l,a_u]$,
\[
h_\sigma(0)\le f_\sigma(b)
\le\sup_{p\in\R}\{h(p)-bp\}
\le f_0(b),
\]
where the last inequality follows from the definition of $h$.
Thus $f_\sigma$ is finite on $[a_l,a_u]$ and, being a supremum
of affine functions, is lower semicontinuous. In particular,
Assumption~\ref{asm:action-cost} holds.
Since $h_\sigma''<0$ and $h_\sigma'(\R)=(a_l,a_u)$, the action
cost $f_\sigma$ is smooth on $(a_l,a_u)$ and the corresponding Hamiltonian is
$h_\sigma$.
We argue that all three equilibria persist for sufficiently small
$\sigma>0$. Substituting the optimal rates into
\eqref{eq:nonunique-hjb} yields a system of four equations in
the variables $(v^1(1,2),v^1(2,1),v^1(2,2),\rho)$.
Writing each equation with $\rho$ subtracted from the right-hand
side and using the state order above, the Jacobian determinants
at A, B, and C are $-16$, $-28$, and $\sqrt{3193}$, respectively.
Since $h$ is smooth in a neighborhood of each of the corresponding
value differences, the system associated with $h_\sigma$ converges
in $C^1$ to the original system near each solution as
$\sigma\downarrow0$. The implicit function theorem therefore
implies that the game with action cost $f_\sigma$ and unchanged
coupling $F$ admits at least three symmetric stationary Nash
equilibria for all sufficiently small $\sigma>0$.
}
\end{Rmk}

\section{Overview of the proof}\label{sec:overview}

We now explain how to derive the three estimates in Section~\ref{ssec:key-estimates}.
Fix an arbitrary sequence of symmetric stationary Nash equilibria $\alpha^n\in\mathfrak{E}_n$, $n\ge2$,
with corresponding equilibrium average cost $\rho^n$ and relative values $v^{n,i}$. We use the notation of Section~\ref{ssec:main-result}. In particular, $\pi^n$ is the invariant law of the joint state process
$\boldsymbol X^n$ under $\alpha^n$, $(\bar\rho,\bar u,\bar m)$ is the unique stationary mean-field equilibrium, and $\bar a_x$ denotes the corresponding rates. Recall $\cD^n$ defined in~\eqref{eq:error}.

In this section, all constants are independent of $n$ and the chosen finite-player equilibria, while constants $c,C>0$ may change from line to line. For $\varphi:\cP^n\to\R$, $m\in\cP^n$, and $z\ne y$,
define the total rate of jumps from $y$ to $z$ and the corresponding change in $\varphi$ (the latter only when $m_y>0$), respectively, by
\begin{equation}\label{eq:overview-jump-data}
\lambda_{yz}^n(m):=nm_y\alpha_{yz}^n(m),\qquad
\delta_{yz}\varphi(m):=
\varphi\left(m+\frac{e_z-e_y}{n}\right)-\varphi(m).
\end{equation}
Then, the generator of $(M^n_t)_{t\ge0}$ is
denoted by $\cL^n:=\cL^{n,\alpha^n}$ and satisfies
\begin{equation}\label{eq:generator}
(\cL^n\varphi)(m):=
\sum_{y:m_y>0}\sum_{z\ne y}
\lambda_{yz}^n(m)\delta_{yz}\varphi(m),\qquad m\in\cP^n.
\end{equation}
As usual, it records the instantaneous expected rate
of change of $\varphi(M_t^n)$ when $M_t^n=m$.
Comparing with the generator $L^{n,\alpha^n}$ in \eqref{eq:general-generator}, we note that 
\begin{equation}\label{eq:empirical-composition}
L^{n,\alpha^n}(\varphi\circ m^n)
=(\cL^{n,\alpha^n}\varphi)\circ m^n.
\end{equation}
We write $\E_m$ and $\P_m$ for expectation and probability
when $M_0^n=m$. By invariance of $\pi^n$,
\begin{equation}\label{eq:overview-invariance}
\E_{\pi^n}[(\cL^{n}\varphi)(M^n)]=0.
\end{equation}
We see that a Lyapunov inequality of the form
\begin{equation}\label{eq:overview-target-generator}
\cL^n\varphi\le-c\cD^n+C/n
\end{equation}
would imply the desired conclusion $\E_{\pi^n}[\cD^n(M^n)]\le C/n$ upon taking expectations under $\pi^n$.

For technical reasons, the proof treats distributions that are close to the boundary of $\cP$ separately. Define $I_\delta:=\{m\in\cP:\min_xm_x\ge\delta\}$, and fix $\delta>0$ small enough so that  $\bar m\in I_{2\delta}$ and $\delta\le\delta_0$, where $\delta_0$ is the constant in Lemma~\ref{lem:occupancy}. This region keeps a positive fraction of players in every state.
Lemma~\ref{lem:occupancy} shows that the probability that the empirical
distribution is outside $I_\delta$ is exponentially small, both at time one and under
the invariant law:
\begin{align}
\sup_{m\in\cP^n}\P_m({M_1^n}\notin I_\delta)
&\le Ce^{-cn},\label{eq:overview-time-one-occupancy}\\
\pi^n(M^n\notin I_\delta)
&\le Ce^{-cn}.\label{eq:overview-stationary-occupancy}
\end{align}

\paragraph{1. Average-cost estimate.}
We first establish Proposition~\ref{prop:cost-estimate}:
\begin{equation}\label{eq:overview-cost}
|\rho^n-\bar\rho|\le C/\sqrt n.
\end{equation}
To show this, Lemma~\ref{lem:corrector} first constructs
$\Psi^n:\cP^n\to[0,C_\Psi]$ which satisfies
$$
\cL^n\Psi^n+c_0\Gamma^n(\Psi^n)
\le-c_1\cD^n+\frac Cn\cK^n+\frac Cn
\quad\text{on}\ I_\delta\cap\cP^n.
$$
Here $\Gamma^n(\Psi^n)$ is the sum of the squared changes in $\Psi^n$
over all possible jumps, each multiplied by the corresponding jump rate.
We define $\cK^n$ in the same way for $\bar v^n$, except that for
jumps larger than one in absolute value we use the absolute change
instead of its square, see \eqref{eq:jump-energy} and \eqref{eq:k-definition} below.
The term $\cK^n/n$ prevents us from obtaining
\eqref{eq:overview-target-generator} directly from this
estimate: at this stage, we have not established a bound
on $\cK^n$ that is uniform in $n$.
We handle this term through the exponential construction
\eqref{eq:overview-exponential-definition}.
Write 
$$
\bar v_+^n:=\max_{m\in\cP^n}\bar v^n(m),\qquad\text{and}\qquad\bar v_-^n:=\min_{m\in\cP^n}\bar v^n(m),
$$
and define
\begin{equation}\label{eq:overview-exponential-definition}
Z_{\pm}^n(m):=\exp \left(
\frac{{\pm}(\bar v^n(m)-\bar v_{\pm}^n)}{\sqrt n}-\kappa\Psi^n(m)
\right),\qquad\ m\in\cP^n.
\end{equation}
For sufficiently small $\kappa>0$,
Step~1 of Section~\ref{ssec:cost-proof} then shows that $Z_{\pm}^n$ satisfies
\begin{equation}\label{eq:overview-exponential-inequality}
\cL^{n,\alpha^n}Z_{\pm}^n
\ge Z_{\pm}^n\left(
\frac{{\pm}(\rho^n-\bar\rho)}{\sqrt n}
+c\cD^n-\frac Cn\right)
\qquad\text{on }I_\delta\cap\cP^n.
\end{equation}
Since $0<Z_{\pm}^n\le1$ and the total jump rate is at most $Cn$, we directly see
\begin{equation}\label{eq:overview-global-generator}
\cL^{n,\alpha^n}Z_{\pm}^n\ge-Cn\qquad\text{on }\cP^n.
\end{equation}
A natural idea is to apply the maximum principle at a maximizer of
$Z_\pm^n$. However, such a maximizer may lie outside $I_\delta$,
where \eqref{eq:overview-exponential-inequality} need not hold.
By \eqref{eq:overview-time-one-occupancy}, after one unit of time
the empirical distribution lies in $I_\delta$ with high probability,
regardless of its initial value.
We therefore choose $m_{\pm}^{0,n}\in\cP^n$ maximizing
$\E_m[Z_{\pm}^n(M_1^n)]$ over $m\in\cP^n$. In Section~\ref{ssec:cost-proof} we show that 
\begin{equation}\label{eq:overview-expected-generator}
\E_{m_{\pm}^{0,n}}[\cL^{n,\alpha^n}Z_{\pm}^n(M_1^n)]
\le0,
\end{equation}
while the estimate $|\cL^n\bar v^n|\le C$ from
Lemma~\ref{lem:preliminary}, together with Dynkin's formula,
Jensen's inequality, the maximality of $m_\pm^{0,n}$, and the
bound $0\le\Psi^n\le C_\Psi$, yields the lower bound
\begin{equation}\label{eq:overview-positive-expectation}
\E_{m_{\pm}^{0,n}}[Z_{\pm}^n(M_1^n)]
\ge c>0.
\end{equation}

Splitting \eqref{eq:overview-expected-generator} into contributions
inside and outside $I_\delta$, using
\eqref{eq:overview-exponential-inequality},
\eqref{eq:overview-global-generator},
\eqref{eq:overview-time-one-occupancy}, and dropping the nonnegative
term involving $Z_{\pm}^n\cD^n$ yields
\begin{align*}
0
&\ge \E_{m_{\pm}^{0,n}}
[\cL^{n,\alpha^n}Z_{\pm}^n(M_1^n)]\\
&=\E_{m_{\pm}^{0,n}}
[\cL^{n,\alpha^n}Z_{\pm}^n(M_1^n)\one_{I_\delta}(M_1^n)] + \E_{m_{\pm}^{0,n}}
[\cL^{n,\alpha^n}Z_{\pm}^n(M_1^n)\one_{\cP^n\setminus I_\delta}(M_1^n)] \\
&\ge
\left(\frac{{\pm}(\rho^n-\bar\rho)}{\sqrt n}-\frac Cn\right)
\E_{m_{\pm}^{0,n}}
[Z_{\pm}^n(M_1^n)\one_{I_\delta}(M_1^n)]
-Cne^{-cn}.
\end{align*}

Now~\eqref{eq:overview-time-one-occupancy} and~{\eqref{eq:overview-positive-expectation}}
imply a positive lower
bound on the expectation multiplying the parentheses.
Rearranging yields
$$
\frac{{\pm}(\rho^n-\bar\rho)}{\sqrt n}
\le \frac Cn+Cne^{-cn}
\le \frac{C}n.
$$
Since this holds for both signs, this shows
\eqref{eq:overview-cost}.

Retaining the nonnegative term involving $Z_{\pm}^n\cD^n$ in the same
calculation and using \eqref{eq:overview-cost} bounds its expectation
on $I_\delta$ by $C/n$. Since both $Z_{\pm}^n$ and $\cD^n$ are bounded and
\eqref{eq:overview-time-one-occupancy} bounds the contribution on $\cP^n\setminus I_\delta$
by $Ce^{-cn}$,
\begin{equation}\label{eq:overview-weighted-discrepancy}
\E_{m_{\pm}^{0,n}}
[Z_{\pm}^n(M_1^n)\cD^n(M_1^n)]\le C/n.
\end{equation}

\paragraph{2. Oscillation bound.}
Next, we establish Proposition~\ref{prop:oscillation-estimate}. The goal is to bound the oscillation of the
average relative values:
\begin{equation}\label{eq:overview-oscillation}
\operatorname{osc}(\bar v^n)=\bar v_+^n-\bar v_-^n\le C\sqrt n.
\end{equation}
Points where $Z_{\pm}^n$ is small contribute little to
$\E_{m_{\pm}^{0,n}}[Z_{\pm}^n(M_1^n)]$.
By \eqref{eq:overview-weighted-discrepancy}, so do points where
$\cD^n$ exceeds a sufficiently large multiple of $1/n$.
Together with the lower bound \eqref{eq:overview-positive-expectation},
these estimates show that there are $\nu_\pm^n\in\cP^n$ with
\begin{equation}\label{eq:overview-selected-populations}
Z_{\pm}^n(\nu_{\pm}^n)\ge c>0,\qquad \cD^n(\nu_{\pm}^n)\le C/n.
\end{equation}
Section~\ref{ssec:oscillation-proof} details this step.
The definitions of $\cD^n$ 
and $Z^n_{\pm}$ turn \eqref{eq:overview-selected-populations} into
\begin{equation}\label{eq:overview-population-localization}
|\nu_\pm^n-\bar m|\le C/\sqrt n,
\end{equation}
and
\be\label{eq:overview-value-localization}
\pm(\bar v_\pm^n-\bar v^n(\nu_\pm^n))\le C\sqrt n.
\ee
For large $n$, \eqref{eq:overview-population-localization} places both points
in a neighborhood needed in Lemma~\ref{lem:local-comparison}, which shows
\begin{equation}\label{eq:overview-local-comparison}
|\bar v^n(\nu_+^n)-\bar v^n(\nu_-^n)|
\le Cn|\nu_+^n-\nu_-^n|+C\le C\sqrt n.
\end{equation}
Combining \eqref{eq:overview-local-comparison} with the bounds in \eqref{eq:overview-value-localization} proves the oscillation bound
\eqref{eq:overview-oscillation}.
Lemma~\ref{lem:preliminary} also shows
$$
|v^{n,i}(\boldsymbol x)-\bar v^n(m^n(\boldsymbol x))|\le C.
$$
Thus, the bound \eqref{eq:overview-oscillation} implies
$\operatorname{osc}(\bar v^n)+\max_{1\le i\le n}\operatorname{osc}(v^{n,i})\le C\sqrt n$, which is
Proposition~\ref{prop:oscillation-estimate}.

\paragraph{3. Stationary error bound.}
Finally, we establish Proposition~\ref{prop:stationary-estimate}:
\begin{equation}\label{eq:overview-stationary-discrepancy}
\E_{\pi^n}[\cD^n(M^n)]\le C/n.
\end{equation}
Step 1 used a lower bound on the expectation of $Z_{\pm}^n$ in
\eqref{eq:overview-positive-expectation}.
Combining the oscillation estimate \eqref{eq:overview-oscillation}
with $\Psi^n\le C_\Psi$ yields the stronger pointwise lower bound
\begin{equation}\label{eq:overview-positive-weight}
Z_{\pm}^n(m)\ge
\exp \left(-\frac{\operatorname{osc}(\bar v^n)}{\sqrt n}-\kappa C_\Psi\right)
\ge c>0\qquad \forall m\in\cP^n.
\end{equation}
We now use $1-Z_\pm^n$ as a nonnegative Lyapunov function.
Combining the average-cost estimate \eqref{eq:overview-cost} with
\eqref{eq:overview-exponential-inequality} and
\eqref{eq:overview-positive-weight},
and using $\cL^{n,\alpha^n}1=0$ yields
\begin{equation}\label{eq:overview-stationary-generator}
\cL^{n,\alpha^n}(1-Z_{\pm}^n)
\le-c\cD^n+C/n
\qquad\text{on }I_\delta\cap\cP^n.
\end{equation}

By \eqref{eq:overview-global-generator},
$$
\cL^{n,\alpha^n}(1-Z_{\pm}^n)
=-\cL^{n,\alpha^n}Z_{\pm}^n
\le Cn
\qquad\text{on }\cP^n.
$$
Stationarity and \eqref{eq:overview-stationary-occupancy} therefore lead to
\begin{align*}
0
&=\E_{\pi^n} \big[
(\cL^{n,\alpha^n}(1-Z_{\pm}^n))(M^n)
\big]\\
&=\E_{\pi^n} \big[
(\cL^{n,\alpha^n}(1-Z_{\pm}^n))(M^n)
\one_{\{M^n\in I_\delta\}}
\big] +\E_{\pi^n} \big[
(\cL^{n,\alpha^n}(1-Z_{\pm}^n))(M^n)
\one_{\{M^n\notin I_\delta\}}
\big]\\
&\le
-c\E_{\pi^n} \big[
\cD^n(M^n)\one_{\{M^n\in I_\delta\}}
\big]
+\frac Cn+Cne^{-cn}.
\end{align*}
Rearranging and using $ne^{-cn}\le C/n$ establishes
\eqref{eq:overview-stationary-discrepancy},
since $\cD^n$ is uniformly bounded and
\eqref{eq:overview-stationary-occupancy} bounds the contribution
from outside $I_\delta$ by $Ce^{-cn}$.
The full proof is presented in Section~\ref{ssec:stationary-proof}.

\section{Auxiliary results}\label{sec:auxiliary}

In this section, we establish several auxiliary results needed in the
proof of our main theorem. We first derive some estimates on the costs
in Section~\ref{ssec:coeff}. In Section~\ref{ssec:corrector}, we construct the auxiliary
function $\Psi^n$ introduced in Section~\ref{sec:overview} and show
that it satisfies a Lyapunov-type inequality. Finally, in Section~\ref{ssec:local-comparison}, we compare the
average relative values $\bar v^n$ at empirical distributions
close to $\bar m$.

\subsection{Cost estimates}\label{ssec:coeff}

This section establishes a few direct consequences of our Assumption~\ref{asm} on the coefficients.

\begin{Lem}\label{lem:selector-costs}
There is a constant $M_0<\infty$ such that
\begin{equation}\label{eq:selected-bounds}
\begin{gathered}
|F(x,m)|\le M_0,\quad f(x,a)\ge-M_0,\quad 
|f(x,\widehat a(x,p))|\le M_0,\quad
|f(x,v)|\le M_0,
\end{gathered}
\end{equation}
for all $x\in[d]$, $m\in\cP$, $a\in A_x$, $p\in\R^{d-1}$, and $v\in\{a_l,a_u\}^{d-1}$.
\end{Lem}

\begin{proof}
First, \ref{asm:lipschitz} and compactness of $\cP$ directly imply the bound for $F$. Next, the definition of $h(x,0)$ implies 
$$
f(x,a)\ge h(x,0)
$$
for every $a\in A_x$.
For fixed $(x,p)\in[d]\times\R^{d-1}$, choose $v_z=a_l$ when $p_z\ge0$ and
$v_z=a_u$ otherwise. Then
$p\cdot v\le p\cdot\widehat a(x,p)$, so optimality of $\widehat a$ yields
$$
f(x,\widehat a(x,p))
\le f(x,v)+p\cdot\big(v-\widehat a(x,p)\big)
\le f(x,v).
$$
Choosing 
$$
M_0 := \max_{x\in[d],\, v\in\{a_l,a_u\}^{d-1}} \, \{|h(x,0)|,\, |f(x,v)|,\,\sup_{m\in\cP}|F(x,m)|\}
$$
shows all the desired bounds for $f$ and $F$.
\end{proof}

\begin{Lem}\label{lem:reference-estimates}
For each $x\in[d]$, set $\bar p_x:=\Delta_x\bar u$, so that $\bar a_x=\widehat a(x,\bar p_x)$.
There are $c,C,\eta>0$ such that every coordinate of $\bar a_x$
lies in $[a_l+\eta,a_u-\eta]$ and, for every $x\in[d]$,
\begin{align}
f(x,a)+a\cdot \bar p_x-h(x,\bar p_x)
&\ge c|a-\bar a_x|^2,
\qquad  \forall a\in A_x,\label{eq:reference-gap}\\
|f(x,\widehat a(x,p))-f(x,\bar a_x)|
&\le C|\widehat a(x,p)-\bar a_x|,
\qquad \forall  p\in\R^{d-1}.
\label{eq:reference-cost}
\end{align}
\end{Lem}

\begin{proof}
Assumption~\ref{asm:hamiltonian} guarantees the existence of small enough $\eta>0$ such that $\bar a_x\in [a_l+\eta,a_u-\eta]^{d-1}$. We first prove \eqref{eq:reference-gap}. By \ref{asm:hamiltonian} again, we may choose a Lipschitz constant $L>0$ for
$\mathrm{D}_p h(x,\cdot)$ near $\bar p_x$. In particular,  since $\mathrm{D}_ph(x,\bar p_x)=\bar a_x$, for small $s$,
$|\mathrm{D}_ph(x,\bar p_x+s)-\bar a_x|\le L|s|$,
so that 
\begin{align*}
h(x,\bar p_x+s)-h(x,\bar p_x)
&=\bar a_x\cdot s
+\int_0^1\big[\mathrm{D}_ph(x,\bar p_x+ts)-\bar a_x\big]\cdot s\,\dt\\
&\ge \bar a_x\cdot s-\int_0^1Lt|s|^2\,\dt\\
&=\bar a_x\cdot s-\frac L2|s|^2.
\end{align*}
Using the definition of $h$, we obtain
$$
f(x,a)+a\cdot \bar p_x-h(x,\bar p_x)
\ge h(x,\bar p_x+s)-h(x,\bar p_x)-a\cdot s
\ge (\bar a_x-a)\cdot s-\frac L2|s|^2.
$$
Applying this with $s=\varepsilon(\bar a_x-a)$ for sufficiently small $\varepsilon>0$ satisfying
$L\varepsilon\le1$ yields \eqref{eq:reference-gap} with
$c=\varepsilon/2$.

For \eqref{eq:reference-cost}, let $p\in\R^{d-1}$ and set $a=\widehat a(x,p)$.
First suppose $|a-\bar a_x|\le\eta/2$.
Then, every coordinate of $a$ lies in
$[a_l+\eta/2,a_u-\eta/2]$.
Choose $v_z=a_l$ when $p_z\ge0$ and $v_z=a_u$ otherwise.
By optimality of $a$ and \eqref{eq:selected-bounds},
$$
\frac{\eta}{2}|p|
\le p\cdot(a-v)
\le f(x,v)-f(x,a)
\le2M_0,
$$
so that $|p|\le4M_0/\eta$.
Optimality of $a$ at $p$ and of $\bar a_x$ at $\bar p_x$ implies
$$
-\bar p_x\cdot(a-\bar a_x)
\le f(x,a)-f(x,\bar a_x)
\le-p\cdot(a-\bar a_x),
$$
which, together with the bound on $|p|$, establishes \eqref{eq:reference-cost} in this case. If $|a-\bar a_x|>\eta/2$, \eqref{eq:selected-bounds} directly yields
$$
|f(x,a)-f(x,\bar a_x)|
\le2M_0
\le\frac{4M_0}{\eta}|a-\bar a_x|,
$$
as desired.
\end{proof}

\subsection[Construction of the auxiliary function]
{Construction of $\Psi^n$}\label{ssec:corrector}

Throughout the convergence proof, we fix an arbitrary
$\alpha^n\in\mathfrak{E}_n$ for each $n\ge2$, and write
$$
L^n:=L^{n,\alpha^n}
\qquad
\text{and}
\qquad
\cL^n:=\cL^{n,\alpha^n}.
$$
For {$v:[d]^n\to\R$}, define
$\Gamma^n(v):=L^n(v^2)-2v{L^n}v$. For $\varphi:\cP^n\to\R$, we make the analogous definition with $\cL^n$. In each case, we see that
\begin{equation}\label{eq:jump-energy}
\begin{aligned}
\Gamma^n(v)(\boldsymbol{x})
&=\sum_i\sum_{z\ne x_i}\alpha_z^{n,i}(\boldsymbol{x})
|v((\boldsymbol{x}^{-i};z))-v(\boldsymbol{x})|^2,\\
\Gamma^n(\varphi)(m)
&=\sum_{y:m_y>0}\sum_{z\ne y}\lambda_{yz}^n(m)|\delta_{yz}\varphi(m)|^2.
\end{aligned}
\end{equation}
Furthermore, we note that, by \eqref{eq:empirical-composition}, 
$\Gamma^n(\varphi\circ m^n)=(\Gamma^n(\varphi))\circ m^n$.
Next, recall the average relative value $\bar v^n$ from \eqref{eq:average-relative-value} and define $w^{n,i}:[d]^n\to\R$ by
\begin{equation}\label{eq:centered-relative-values}
w^{n,i}(\boldsymbol{x})
:=v^{n,i}(\boldsymbol{x})-\bar v^n(m^n(\boldsymbol{x})).
\end{equation}

For $\boldsymbol{x}\in[d]^n$, write $m:=m^n(\boldsymbol{x})$ and set
\begin{equation}\label{eq:centered-error-functions}
\widehat w^{n,i}:=w^{n,i}-\bar u_{x_i}+m\cdot\bar u,\qquad
\cH:=\frac1n\sum_i(\widehat w^{n,i})^2,\qquad
\cG:=\frac1n\sum_i\Gamma^n(\widehat w^{n,i}).
\end{equation}

Recall $\ell^{n,i}$ from \eqref{eq:running-cost}.
Define the average running cost $\bar\ell^n$ by
\begin{equation}\label{eq:average-running-cost}
\bar\ell^n:=\frac1n\sum_i\ell^{n,i}.
\end{equation}
By permutation equivariance, $\cH$, $\cG$, and $\bar\ell^n$
depend on $\boldsymbol x$ only through $m=m^n(\boldsymbol x)$, and, with a slight abuse of notation, we use the same symbols when viewed as functions on $\cP^n$.

We also set
\begin{equation}\label{eq:population-quadratic}
Q(z):=\sum_x\frac{z_x^2}{\bar m_x},\qquad z\in\R^d.
\end{equation}
Note that this is well-defined since $\bar m_x>0$ by Proposition~\ref{prop:mfg}.
For $t\in\R$ and $m\in\cP^n$, set
\begin{equation}\label{eq:k-definition}
\chi(t):=\min\{t^2,|t|\},\qquad
\cK^n(m):=
\sum_{y:m_y>0}\sum_{z\ne y}
\lambda_{yz}^n(m)\chi(\delta_{yz}\bar v^n(m)).
\end{equation}

Recall $I_\delta$ and $\delta$ from Section~\ref{sec:overview}. We first collect some estimates in Lemma~\ref{lem:preliminary} and then construct $\Psi^n$ in Lemma~\ref{lem:corrector}.

\begin{Lem}\label{lem:preliminary}
There are $c,C>0$ such that the following estimates hold for
every $n\ge2$ and $\alpha^n\in\mathfrak{E}_n$.
For any $\boldsymbol{x}\in[d]^n$, set
$m:=m^n(\boldsymbol{x})\in\cP^n$. Then, for every $i\in[n]$,
\begin{equation}\label{eq:relative-value-bounds}
|w^{n,i}(\boldsymbol{x})|\le C,\qquad
|(\cL^n\bar v^n)(m)|
=|\rho^n-\bar\ell^n(m)|\le C.
\end{equation}
The average running cost $\bar\ell^{n}$ satisfies
\begin{equation}\label{eq:residual}
|\bar\ell^n(m)-\bar\rho|
\le C\sqrt{\cD^n(m)}+\frac Cn.
\end{equation}
Moreover,
\begin{equation}\label{eq:h-bounds}
\begin{aligned}
\cG(m)\ge2a_l\cH(m),\qquad 
(\cL^n\cH)(m)
\ge\frac12\cG(m)-C\big(\cD^n(m)+n^{-2}\big),
\end{aligned}
\end{equation}
and
\be\label{eq:h-jump-bound}
\Gamma^n(\cH)(m)\le C\cG(m).
\ee
Finally, the function $m\mapsto Q(m-\bar m)$ satisfies
\begin{equation}\label{eq:q-bounds}
\begin{aligned}
\big(\cL^n(Q(\,\cdot-\bar m))\big)(m)
\le-c|m-\bar m|^2+C\cA^n(m)+\frac Cn,\qquad 
\Gamma^n\big(Q(\,\cdot-\bar m)\big)(m)
\le\frac Cn.
\end{aligned}
\end{equation}
\end{Lem}

\begin{proof}
\emph{Step 1.} We first prove \eqref{eq:relative-value-bounds}.
The estimates \eqref{eq:selected-bounds} and
\eqref{eq:nash-fixed-n-bound} imply
\begin{equation}\label{eq:coeff}
|\ell^{n,i}(\boldsymbol{x})|+|\rho^n|\le C,
\qquad i\in[n],\quad \boldsymbol{x}\in[d]^n.
\end{equation}

Fix distinct players $i,j$ and set $g:=v^{n,i}-v^{n,j}$.
By permutation equivariance, $g(\boldsymbol{x})=0$ whenever $x_i=x_j$.
Suppose that $g$ attains a positive maximum at $\boldsymbol{x}$.
Then $x_i\ne x_j$, and either player can jump to the other player's
state at rate at least $a_l$. After either jump, $g$ vanishes.
No other jump can increase $g$. By \eqref{eq:coeff} and the Nash equations,
\begin{align*}
-C\le\ell^{n,j}(\boldsymbol{x})-\ell^{n,i}(\boldsymbol{x})
&=(L^ng)(\boldsymbol{x})\\
&\le \alpha_{x_j}^{n,i}(\boldsymbol{x})
\big(g((\boldsymbol{x}^{-i};x_j))-g(\boldsymbol{x})\big)
+\alpha_{x_i}^{n,j}(\boldsymbol{x})
\big(g((\boldsymbol{x}^{-j};x_i))-g(\boldsymbol{x})\big)\\
&\le -2a_l\max g.
\end{align*} 
This shows that $\max g\le C$. Interchanging $i$ and $j$ yields
$\|v^{n,i}-v^{n,j}\|_\infty\le C$.
Consequently,
$$
|w^{n,i}(\boldsymbol{x})|
=
\Big|\frac1n\sum_{j=1}^n
\big(v^{n,i}(\boldsymbol{x})-v^{n,j}(\boldsymbol{x})\big)\Big|
\le C,
$$
which proves the first bound in \eqref{eq:relative-value-bounds}.

For the second estimate, note that averaging the Nash system \eqref{eq:nash} over the players and applying
\eqref{eq:empirical-composition} shows
\be\label{eq:averaged-nash}
(\cL^n\bar v^n)(m)=\rho^n-\bar\ell^n(m),
\qquad m\in\cP^n.
\ee
Now, by \eqref{eq:coeff} and the definition of
$\bar\ell^n$,
$$
|(\cL^n\bar v^n)(m)|
\le |\rho^n|+|\bar\ell^n(m)|
\le C,
\qquad m\in\cP^n.
$$
This proves the second inequality in \eqref{eq:relative-value-bounds}.

\medskip

\emph{Step 2. Estimates of $\bar\ell^n$, $\cH$, and $\cG$.}
Fix $\boldsymbol{x}\in[d]^n$ and write $m:=m^n(\boldsymbol{x})$.
By \eqref{eq:centered-error-functions} and Step 1,
$$
\sum_i\widehat w^{n,i}(\boldsymbol{x})=0,
\qquad |\widehat w^{n,i}(\boldsymbol{x})|\le C.
$$

We first prove \eqref{eq:residual}. For $x\in[d]$, set
$$
c_x^0:=f(x,\bar a_x)+F(x,\bar m).
$$
The mean-field HJB equation \eqref{eq:mfg} and $\bar m\bar a=0$ imply
$$
\bar\rho
=\sum_x\bar m_xc_x^0+(\bar m\bar a)\cdot\bar u
=\sum_x\bar m_xc_x^0.
$$
For $m=m^n(\boldsymbol{x})$, we therefore have
$$
\bar\ell^n(m)-\bar\rho
=\frac1n\sum_i\big(\ell^{n,i}(\boldsymbol{x})-c_{x_i}^0\big)
+\sum_x(m_x-\bar m_x)c_x^0.
$$
We estimate the first sum using \eqref{eq:reference-cost},
Lipschitz continuity of $F$, and
$|\mu^{n,-i}(\boldsymbol{x})-m|\le C/n$, which imply
$$
|\ell^{n,i}(\boldsymbol{x})-c_{x_i}^0|
\le C|\alpha^{n,i}(\boldsymbol{x})-\bar a_{x_i}|
+C|m-\bar m|+C/n.
$$
Since the constants $c_x^0$ are finite, it follows that
\begin{align*}
|\bar\ell^n(m)-\bar\rho|
&\le \frac1n\sum_i
|\ell^{n,i}(\boldsymbol{x})-c_{x_i}^0|
+C|m-\bar m|\\
&\le C\sum_{x}m_x|\alpha_x^n(m)-\bar a_x|
+C|m-\bar m|+C/n\\
&\le C\sqrt{\cA^n(m)}+C|m-\bar m|+C/n\\
&\le C\sqrt{\cD^n(m)}+C/n.
\end{align*}
The penultimate inequality follows from Cauchy--Schwarz and
$\sum_xm_x=1$. The last follows from \eqref{eq:error}. This shows \eqref{eq:residual}.

\smallskip
We next derive the bounds for $\cH$ and $\cG$.
Define $R^{n,i}:[d]^n\to\R$ by
$$
R^{n,i}(\boldsymbol{x})
:=\ell^{n,i}(\boldsymbol{x})
+\alpha^{n,i}(\boldsymbol{x})\cdot\bar p_{x_i}-\bar\rho.
$$
By the mean-field HJB equation in \eqref{eq:mfg},
$\bar\rho=c_{x_i}^0+\bar a_{x_i}\cdot\bar p_{x_i}$, so
$$
R^{n,i}(\boldsymbol{x})
=(\ell^{n,i}(\boldsymbol{x})-c_{x_i}^0)
+(\alpha^{n,i}(\boldsymbol{x})-\bar a_{x_i})\cdot\bar p_{x_i}.
$$
Using the preceding bound on $|\ell^{n,i}(\boldsymbol{x})-c_{x_i}^0|$
and boundedness of $\bar p_x$ on $[d]$, we obtain
$$
|R^{n,i}(\boldsymbol{x})|
\le C\big(|\alpha^{n,i}(\boldsymbol{x})-\bar a_{x_i}|
+|m-\bar m|+n^{-1}\big).
$$
Since $n^{-1}\sum_i|\alpha^{n,i}(\boldsymbol{x})-\bar a_{x_i}|^2
=\cA^n(m)$, this leads to
\begin{equation}\label{eq:residual-square}
\frac1n\sum_i|R^{n,i}(\boldsymbol{x})|^2
\le C\big(\cD^n(m)+n^{-2}\big).
\end{equation}
Next, we compute $\cL^n\cH$.
Recall that
$$
\widehat w^{n,i}(\boldsymbol{x})
=v^{n,i}(\boldsymbol{x})-\bar v^n(m)
-\bar u_{x_i}+\frac1n\sum_j\bar u_{x_j}.
$$
Applying $L^n$ to this expression and using the Nash system
\eqref{eq:nash}, \eqref{eq:averaged-nash}, and
\eqref{eq:empirical-composition} yields
\begin{align*}
(L^n\widehat w^{n,i})(\boldsymbol{x})
&=(\rho^n-\ell^{n,i}(\boldsymbol{x}))
-(\rho^n-\bar\ell^n(m))-\alpha^{n,i}(\boldsymbol{x})\cdot\bar p_{x_i}
+\frac1n\sum_j
\alpha^{n,j}(\boldsymbol{x})\cdot\bar p_{x_j}\\
&=\frac1n\sum_jR^{n,j}(\boldsymbol{x})-R^{n,i}(\boldsymbol{x}).
\end{align*}
We next apply the identity
$L^n(v^2)=\Gamma^n(v)+2vL^nv$
to each $\widehat w^{n,i}$.
Since $\cH\circ m^n=n^{-1}\sum_i(\widehat w^{n,i})^2$,
\eqref{eq:empirical-composition} shows
\begin{equation}\label{eq:centered-square-generator}
\begin{aligned}
(\cL^n\cH)(m)
&=\frac1n\sum_i
L^n\big((\widehat w^{n,i})^2\big)(\boldsymbol{x})\\
&=\frac1n\sum_i\Gamma^n(\widehat w^{n,i})(\boldsymbol{x})
+\frac2n\sum_i\widehat w^{n,i}(\boldsymbol{x})
(L^n\widehat w^{n,i})(\boldsymbol{x})\\
&=\cG(m)+\frac2n\sum_i\widehat w^{n,i}(\boldsymbol{x})
\big(\frac1n\sum_jR^{n,j}(\boldsymbol{x})-R^{n,i}(\boldsymbol{x})\big)\\
&=\cG(m)-\frac2n\sum_i
\widehat w^{n,i}(\boldsymbol{x})R^{n,i}(\boldsymbol{x}).
\end{aligned}
\end{equation}
The third equality uses the definition of $\cG$ and the expression
for $L^n\widehat w^{n,i}$ just established.
The last equality uses $\sum_i\widehat w^{n,i}(\boldsymbol{x})=0$,
since $n^{-1}\sum_jR^{n,j}(\boldsymbol{x})$ is independent of $i$.

To bound the sum, we first show that $\cG(m)\ge2a_l\cH(m)$.
Put $b_{ij}:=\widehat w^{n,i}-\widehat w^{n,j}$.
If $x_i\ne x_j$, the jump of player $i$ to $x_j$ or of
player $j$ to $x_i$ makes $b_{ij}$ zero by permutation
equivariance.
Each jump has rate at least $a_l$, so \eqref{eq:jump-energy} yields
\begin{equation}\label{eq:pairwise-jump-bound}
\Gamma^n(b_{ij})(\boldsymbol{x})
\ge2a_l|b_{ij}(\boldsymbol{x})|^2.
\end{equation}
Clearly, if $x_i=x_j$, then $b_{ij}(\boldsymbol{x})=0$ so the inequality holds for all $\boldsymbol x\in[d]^n$.
Next, we use the elementary identity
$$
\sum_{i,j}(q_i-q_j)^2=2n\sum_iq_i^2
\qquad\text{when }\sum_iq_i=0.
$$
Since $\sum_i\widehat w^{n,i}(\boldsymbol{x})=0$, applying it
with $q_i=\widehat w^{n,i}(\boldsymbol{x})$ yields
\begin{equation}\label{eq:pairwise-square}
\sum_{i,j}|b_{ij}(\boldsymbol{x})|^2
=2n\sum_i|\widehat w^{n,i}(\boldsymbol{x})|^2
=2n^2\cH(m).
\end{equation}
For any $\boldsymbol{x},\boldsymbol{x}'\in[d]^n$,
the differences
$q_i=\widehat w^{n,i}(\boldsymbol{x}')
-\widehat w^{n,i}(\boldsymbol{x})$
also sum to zero. Applying the elementary identity above again,
$$
\sum_i
|\widehat w^{n,i}(\boldsymbol{x}')
-\widehat w^{n,i}(\boldsymbol{x})|^2
=
\frac1{2n}\sum_{i,j}
|b_{ij}(\boldsymbol{x}')-b_{ij}(\boldsymbol{x})|^2,\quad \text{so that}\quad \sum_i\Gamma^n(\widehat w^{n,i}) = \frac{1}{2n}\sum_{i,j}\Gamma^n(b_{ij}).
$$
Altogether, we conclude
\begin{align*}
\cG(m)
&=\frac1n\sum_i
\Gamma^n(\widehat w^{n,i})(\boldsymbol{x})\\
&=\frac1{2n^2}\sum_{i,j}
\Gamma^n(b_{ij})(\boldsymbol{x})\\
&\ge\frac{a_l}{n^2}\sum_{i,j}
|b_{ij}(\boldsymbol{x})|^2=2a_l\cH(m).
\end{align*}
The inequality uses \eqref{eq:pairwise-jump-bound},
and the last equality is \eqref{eq:pairwise-square}. This shows the first inequality in \eqref{eq:h-bounds}. To establish the second inequality in \eqref{eq:h-bounds}, we estimate
the term subtracted from $\cG(m)$ in
\eqref{eq:centered-square-generator}:
\begin{align*}
\Big|\frac2n\sum_i
\widehat w^{n,i}(\boldsymbol{x})R^{n,i}(\boldsymbol{x})\Big|
&\le2\sqrt{\cH(m)}
\Big(\frac1n\sum_i|R^{n,i}(\boldsymbol{x})|^2\Big)^{1/2}\\
&\le C\sqrt{\cG(m)}\sqrt{\cD^n(m)+n^{-2}}\\
&\le\frac12\cG(m)+C\big(\cD^n(m)+n^{-2}\big).
\end{align*}
The first inequality follows from Cauchy--Schwarz.
The second uses $\cH(m)\le\cG(m)/(2a_l)$ and
\eqref{eq:residual-square}, and the last follows from
Young's inequality. Consequently,
\eqref{eq:centered-square-generator} yields
$$
(\cL^n\cH)(m)
\ge\cG(m)
-\Big|\frac2n\sum_i
\widehat w^{n,i}(\boldsymbol{x})R^{n,i}(\boldsymbol{x})\Big|\ge\frac12\cG(m)-C\big(\cD^n(m)+n^{-2}\big),
$$
establishing {the} second inequality in \eqref{eq:h-bounds}.

\smallskip
Finally, we prove $\Gamma^n(\cH)(m)\le C\cG(m)$,
as claimed in \eqref{eq:h-jump-bound}.
For $\boldsymbol{x}'\in[d]^n$, set $m':=m^n(\boldsymbol{x}')$.
By definition of $\cH$,
\begin{align*}
|\cH(m')-\cH(m)|^2
&=\Big|\frac1n\sum_i
\big[
(\widehat w^{n,i}(\boldsymbol{x}'))^2
-(\widehat w^{n,i}(\boldsymbol{x}))^2
\big]\Big|^2\\
&\le\frac C{n^2}
\Big(\sum_i
|\widehat w^{n,i}(\boldsymbol{x}')
-\widehat w^{n,i}(\boldsymbol{x})|\Big)^2\\
&\le\frac Cn\sum_i
|\widehat w^{n,i}(\boldsymbol{x}')
-\widehat w^{n,i}(\boldsymbol{x})|^2.
\end{align*}
The first inequality uses the elementary identity $
a^2-b^2=(a+b)(a-b)$ and boundedness of $\widehat w^{n,i}$, which follows from
\eqref{eq:relative-value-bounds} and \eqref{eq:centered-error-functions}.
The second inequality is Cauchy--Schwarz. We apply this with
$\boldsymbol{x}'=(\boldsymbol{x}^{-j};z)$,
multiply by $\alpha_z^{n,j}(\boldsymbol{x})$, and sum over
$j\in[n]$ and $z\ne x_j$.
By \eqref{eq:jump-energy} and \eqref{eq:empirical-composition},
this leads to
$$
\Gamma^n(\cH)(m) =\Gamma^n(\cH\circ m^n)(\boldsymbol{x})\le\frac Cn\sum_i
\Gamma^n(\widehat w^{n,i})(\boldsymbol{x})=C\cG(m),
$$
which proves \eqref{eq:h-jump-bound}.

\medskip
\emph{Step 3. Proof of \eqref{eq:q-bounds}.}
Note that
$$
\mathrm{D}Q(z)[v]=2\sum_x\frac{z_xv_x}{\bar m_x},
\qquad z,v\in\R^d.
$$

\smallskip
We first show that, for $z\in\R^d$ with $\sum_xz_x=0$ and $\xi_x:=z_x/\bar m_x$,
\begin{equation}\label{eq:weighted}
\mathrm{D}Q(z)[z\bar a]=2\sum_{x,y}\bar m_x\bar a_{xy}\xi_x\xi_y=-\sum_x\sum_{y\ne x}\bar m_x\bar a_{xy}(\xi_y-\xi_x)^2
\le-2a_lQ(z).
\end{equation}
Indeed, the first equality follows from the formula for $\mathrm{D}Q$.
The second equality follows from expanding the square and
$\sum_y\bar a_{xy}=0$ and $\sum_x\bar m_x\bar a_{xy}=0$.
For the inequality, we use $\bar a_{xy}\ge a_l$ for $x\ne y$,
$\bar m_y\le1$, and $\sum_x\bar m_x\xi_x=\sum_xz_x=0$, to see that
\begin{align*}
\sum_x\sum_{y\ne x}\bar m_x\bar a_{xy}(\xi_y-\xi_x)^2
&\ge a_l\sum_{x,y}\bar m_x\bar m_y(\xi_y-\xi_x)^2=2a_l\Big(\sum_x\bar m_x\xi_x^2
-\Big(\sum_x\bar m_x\xi_x\Big)^2\Big)
=2a_lQ(z).
\end{align*}

Now fix $m\in\cP^n$ and set $z:=m-\bar m$.  For $x\ne y$, put $h_{xy}:=(e_y-e_x)/n$.
Expanding the definition of $Q$ yields
\begin{equation}\label{eq:q-increment}
Q(z+h_{xy})-Q(z)
=\mathrm{D}Q(z)[h_{xy}]+Q(h_{xy}),
\qquad
Q(h_{xy})=\frac1{n^2}
\left(\frac1{\bar m_x}+\frac1{\bar m_y}\right).
\end{equation}
The generator identity \eqref{eq:generator} therefore implies
\begin{equation}\label{eq:q-generator}
\begin{aligned}
\big(\cL^n(Q(\,\cdot-\bar m))\big)(m)
&=\sum_{x}\sum_{y\ne x}\lambda_{xy}^n(m)
\big(\mathrm{D}Q(z)[h_{xy}]+Q(h_{xy})\big)\\
&=\mathrm{D}Q(z)[m\alpha^n(m)]
+\frac1n\sum_{x}\sum_{y\ne x}
m_x\alpha_{xy}^n(m)
\left(\frac1{\bar m_x}+\frac1{\bar m_y}\right).
\end{aligned}
\end{equation}
Here, the second equality uses the linearity of $v\mapsto \mathrm{D}Q(z)[v]$
and
$$
\sum_{x}\sum_{y\ne x}\lambda_{xy}^n(m)h_{xy}
=m\alpha^n(m).
$$
The second term in \eqref{eq:q-generator} is bounded by $C/n$,
since the rates are bounded, $\sum_xm_x=1$, and the coordinates
of $\bar m$ are fixed and positive.

\smallskip
It remains to estimate $\mathrm{D}Q(z)[m\alpha^n(m)]$.
Set
$$
b:=m\big(\alpha^n(m)-\bar a\big).
$$
Since $\bar m\bar a=0$, we may write
\begin{equation}\label{eq:population-drift-decomposition}
m\alpha^n(m)
=m\bar a+b
=(m-\bar m)\bar a+b
=z\bar a+b.
\end{equation}
We first show that $|b|^2\le d\cA^n(m)$:
\begin{align*}
|b|^2
&\le\sum_xm_x\Big(
|\alpha_x^n(m)-\bar a_x|^2
+\Big|\sum_{y\ne x}
(\alpha_{xy}^n(m)-\bar a_{xy})\Big|^2
\Big)\\
&\le d\sum_{x}m_x|\alpha_x^n(m)-\bar a_x|^2
=d\cA^n(m).
\end{align*}
The first inequality uses Cauchy--Schwarz and $\sum_xm_x=1$.
The second squared term is the square of the diagonal entry in row $x$
of $\alpha^n(m)-\bar a$, which is minus the sum of the other
entries in that row.
The second inequality uses Cauchy--Schwarz, and the last
equality follows from \eqref{eq:error}.

We can now estimate the first term in \eqref{eq:q-generator}:
\begin{align*}
\mathrm{D}Q(z)[m\alpha^n(m)]
&=\mathrm{D}Q(z)[z\bar a]+\mathrm{D}Q(z)[b]\\
&\le-2a_lQ(z)+2\sum_x\frac{z_xb_x}{\bar m_x}\\
&\le-a_lQ(z)+\frac1{a_l}\sum_x\frac{b_x^2}{\bar m_x}\\
&\le-a_lQ(z)+C|b|^2\\
&\le-c|m-\bar m|^2+C\cA^n(m).
\end{align*}
The first equality uses \eqref{eq:population-drift-decomposition}. The first inequality uses \eqref{eq:weighted}, and the second
follows from Young's inequality applied to each $z_xb_x$.
The remaining inequalities use the preceding bound for $|b|^2$ and
$Q(z)\ge|z|^2$.

Combining this estimate with the $C/n$ bound for the second
term in \eqref{eq:q-generator} yields
$$
\big(\cL^n(Q(\,\cdot-\bar m))\big)(m)
\le-c|m-\bar m|^2+C\cA^n(m)+C/n,
$$
which proves the first inequality in \eqref{eq:q-bounds}.

\smallskip
Finally, we bound $\Gamma^n(Q(\,\cdot-\bar m))$.
 \eqref{eq:q-increment} implies
$$
|Q(z+h_{xy})-Q(z)|\le C/n,
$$
because $z=m-\bar m$ is bounded and $|h_{xy}|=\sqrt2/n$.
Moreover,
$$
\sum_{x}\sum_{y\ne x}\lambda_{xy}^n(m)
\le n(d-1)a_u.
$$
Substituting these bounds into \eqref{eq:jump-energy} yields
\begin{align*}
\Gamma^n\big(Q(\,\cdot-\bar m)\big)(m)
&=\sum_{x}\sum_{y\ne x}\lambda_{xy}^n(m)
|Q(z+h_{xy})-Q(z)|^2\le\frac C{n^2}
\sum_{x}\sum_{y\ne x}\lambda_{xy}^n(m)
\le\frac Cn,
\end{align*}
as desired.
This completes the proof of Lemma~\ref{lem:preliminary}.
\end{proof}

For $x\in[d]$, define $\mu_x^{n,-}$ on
$\{m\in\cP^n:m_x>0\}$, with values in $\cP^{n-1}$, by
$$
\mu_x^{n,-}(m):=\frac{nm-e_x}{n-1}.
$$
Recall $v_x^n$ from Proposition~\ref{prop:nash}. On the same domain, set $w_x^n(m):=v_x^n(m)-\bar v^n(m)$,
and extend it by $w_x^n(m):=0$ whenever $m_x=0$. We also write $w^n:\cP^n\to\R^d$ for the vector-valued function
$w^n(m):=(w_x^n(m))_{x\in[d]}$. Next, define $\Phi:\cP^n\to\R$ by
\begin{equation}\label{eq:phi-definition}
\Phi(m):=(m-\bar m)\cdot(w^n(m)-\bar u),
\end{equation}
and lastly, for positive constants $\alpha_0,\beta_0,C_*$, define
$\Psi^n:\cP^n\to\R$ by
\begin{equation}\label{eq:auxiliary-function}
\Psi^n(m):=\Phi(m)+\alpha_0Q(m-\bar m)-\beta_0\cH(m)+C_*.
\end{equation}
The term $\Phi$ allows us to control the difference in transition rates.
We add a multiple of $Q$ to control the distance from $\bar m$ and
subtract a multiple of $\cH$ to control changes in the centered
relative values.

\begin{Lem}\label{lem:corrector}
There are $\alpha_0,\beta_0,C_*,c_0,c_1,C,C_\Psi>0$ {such that}, for sufficiently large $n$, the function $\Psi^n$ defined in \eqref{eq:auxiliary-function} satisfies
\begin{equation}\label{eq:corrector}
0\le\Psi^n\le C_\Psi\quad\text{on }\cP^n,\qquad
\cL^n\Psi^n+c_0\Gamma^n(\Psi^n)
\le-c_1\cD^n+\frac Cn\cK^n+\frac Cn
\quad\text{on } I_\delta\cap\cP^n.
\end{equation}
\end{Lem}

\begin{proof}
\emph{Step 1. Boundedness of $\Phi$.}
For $\boldsymbol{x}\in[d]^n$ and $m=m^n(\boldsymbol{x})$,
we note that
$w^{n,i}(\boldsymbol{x})=w_{x_i}^n(m)$.
Consequently, the bound \eqref{eq:relative-value-bounds}, the convention $w_x^n(m)=0$
when $m_x=0$, and $\sum_iw^{n,i}=0$ imply
$$
|w_x^n(m)|\le C,\qquad m\cdot w^n(m)=0,
\qquad m\in\cP^n.
$$
Then, using the definition \eqref{eq:phi-definition},
\begin{equation}\label{eq:phi-representation}
\Phi(m)=-\bar m\cdot w^n(m)-m\cdot\bar u+\bar m\cdot\bar u,
\end{equation}
which shows that $|\Phi(m)|\le C$ on $\cP^n$.

For the remaining estimates, fix $m\in I_\delta\cap\cP^n$,
and take $n$ large enough that $n\delta\ge2$.
Every state then contains at least two players and remains occupied after any single player jumps. In particular, all values of
$\mu_x^{n,-}$ and $v_x^n$ below are defined.

\smallskip
\emph{Bound for $\Gamma^n(\Phi)$.}
Choose $\boldsymbol{x}\in[d]^n$ with $m^n(\boldsymbol{x})=m$.
For $i\ne j$, write $x=x_i$ and $y=x_j$.
For $z\ne y$, the definition \eqref{eq:centered-error-functions} implies
$$
\widehat w^{n,i}((\boldsymbol{x}^{-j};z))
-\widehat w^{n,i}(\boldsymbol{x})
=\delta_{yz}w_x^n(m)+\frac{\bar u_z-\bar u_y}{n}.
$$
Hence,
\begin{align*}
\cG(m)
&=\frac1n\sum_i\Gamma^n(\widehat w^{n,i})(\boldsymbol{x})\\
&\ge \frac1n\sum_i\sum_{j\ne i}\sum_{z\ne x_j}
\alpha_z^{n,j}(\boldsymbol{x})
\left|
\widehat w^{n,i}((\boldsymbol{x}^{-j};z))
-\widehat w^{n,i}(\boldsymbol{x})
\right|^2\\
&=\sum_{x,y}\sum_{z\ne y}
m_x(nm_y-\one_{\{x=y\}})\alpha_{yz}^n(m)
\Big|\delta_{yz}w_x^n(m)+\frac{\bar u_z-\bar u_y}{n}\Big|^2.
\end{align*}
Here, the inequality follows by omitting the non-negative contributions of player $i$ from
$\Gamma^n(\widehat w^{n,i})$. 
For the last equality, we grouped the remaining terms by
$x=x_i$ and $y=x_j$.
Indeed, there are $nm_x$ choices of player $i$ in state $x$,
which contributes the factor $m_x$ after averaging. For each such choice, there are $nm_y-\one_{\{x=y\}}$ other
players in state $y$, each using rate $\alpha_{yz}^n(m)$ for $z\ne y$.

Next, since $m_x,m_y\ge\delta$, $n\delta\ge2$, and
$\alpha_{yz}^n(m)\ge a_l$,
$$
m_x(nm_y-\one_{\{x=y\}})\alpha_{yz}^n(m)
\ge\frac{a_l\delta^2n}{2}.
$$
Using the elementary inequality $|r-s|^2\le2r^2+2s^2$ and boundedness of $\bar u$, we obtain
\begin{equation}\label{eq:w-increments}
\sum_{x,y}\sum_{z\ne y}|\delta_{yz}w_x^n(m)|^2
\le2\sum_{x,y}\sum_{z\ne y}
\Big|\delta_{yz}w_x^n(m)+\frac{\bar u_z-\bar u_y}{n}\Big|^2
+\frac C{n^2}\le\frac Cn\cG(m)+\frac C{n^2}.
\end{equation}
By \eqref{eq:phi-representation},
$$
\delta_{yz}\Phi(m)
=-\sum_x\bar m_x\delta_{yz}w_x^n(m)
-\frac{\bar u_z-\bar u_y}{n}.
$$
Altogether, this leads to
\begin{equation}\label{eq:phi-jump-bound}
\begin{aligned}
\Gamma^n(\Phi)(m)
&=\sum_y\sum_{z\ne y}
\lambda_{yz}^n(m)|\delta_{yz}\Phi(m)|^2\\
&\le C\sum_y\sum_{z\ne y}\lambda_{yz}^n(m)
\Big(\sum_x|\delta_{yz}w_x^n(m)|^2+\frac1{n^2}\Big)\\
&\le Cn\sum_{x,y}\sum_{z\ne y}
|\delta_{yz}w_x^n(m)|^2+C/n\\
&\le C\cG(m)+C/n.
\end{aligned}
\end{equation}
Indeed, the first inequality follows from the expression for
$\delta_{yz}\Phi(m)$ and Cauchy--Schwarz.
The second uses $\lambda_{yz}^n(m)\le Cn$ and
$\sum_y\sum_{z\ne y}\lambda_{yz}^n(m)\le Cn$.
The last follows from \eqref{eq:w-increments}.

\smallskip
\emph{Bound for $\cL^n\Phi$.}
We first derive an identity for $\cL^nw_x^n$ and then use it to derive the bound for $\cL^n\Phi$.
Throughout this calculation, $m\in I_\delta\cap\cP^n$ and
$n\delta\ge2$.

For $x\in[d]$ and $z\ne x$, define
\begin{align*}
p_{xz}^n(m)
&:=v_z^n\Big(m+\frac{e_z-e_x}{n}\Big)-v_x^n(m),\\
q_{xz}^n(m)
&:=v_z^n(m)-v_x^n(m)
=w_z^n(m)-w_x^n(m),
\end{align*}
and write $p_x^n(m):=(p_{xz}^n(m))_{z\ne x}$ and
$q_x^n(m):=(q_{xz}^n(m))_{z\ne x}$. By the Nash system \eqref{eq:nash}, $\alpha_x^n(m)=\widehat a(x,p_x^n(m))$ and
\begin{equation}\label{eq:statewise-nash}
\begin{aligned}
\rho^n
&=h(x,p_x^n(m))+F(x,\mu_x^{n,-}(m))+\sum_y\sum_{z\ne y}
(nm_y-\one_{\{x=y\}})\alpha_{yz}^n(m)\delta_{yz}v_x^n(m)\\
&=h(x,p_x^n(m))+F(x,\mu_x^{n,-}(m))
+(\cL^nv_x^n)(m)
-\sum_{z\ne x}\alpha_{xz}^n(m)\delta_{xz}v_x^n(m).
\end{aligned}
\end{equation}
Indeed, for a player in state $x$, there are
$nm_y-\one_{\{x=y\}}$ other players in state $y$, which explains the coefficients in the first sum.

Using the definitions of
$p_{xz}^n$, $q_{xz}^n$, and $w_x^n$, we obtain
\begin{equation}\label{eq:pq-increments}
p_{xz}^n(m)-q_{xz}^n(m)
=\delta_{xz}v_z^n(m)
=\delta_{xz}\bar v^n(m)+\delta_{xz}w_z^n(m).
\end{equation}
Combining \eqref{eq:statewise-nash} and \eqref{eq:averaged-nash},
and using $w_x^n=v_x^n-\bar v^n$, we obtain
\begin{equation}\label{eq:tagged}
\begin{aligned}
(\cL^nw_x^n)(m)
&=\bar\ell^n(m)-h(x,p_x^n(m))-F(x,\mu_x^{n,-}(m))+\sum_{z\ne x}\alpha_{xz}^n(m)\delta_{xz}v_x^n(m)\\
&=\bar\ell^n(m)-f(x,\alpha_x^n(m))-F(x,\mu_x^{n,-}(m))-\alpha_x^n(m)\cdot q_x^n(m)+E_x^n(m),
\end{aligned}
\end{equation}
where
\begin{equation}\label{eq:tagged-error}
E_x^n(m)
:=\sum_{z\ne x}\alpha_{xz}^n(m)
\big(\delta_{xz}w_x^n(m)-\delta_{xz}w_z^n(m)\big).
\end{equation}
The second equality in \eqref{eq:tagged} used
$h(x,p_x^n(m))=f(x,\alpha_x^n(m))
+\alpha_x^n(m)\cdot p_x^n(m)$ and
\eqref{eq:pq-increments}.

\smallskip
We now compute $\cL^n\Phi$:
\begin{align}
(\cL^n\Phi)(m)
={}&-\sum_x\bar m_x(\cL^nw_x^n)(m)
-\sum_xm_x\alpha_x^n(m)\cdot\bar p_x\notag\\
={}&-\bar\ell^n(m)
+\sum_x\bar m_x
\big\{f(x,\alpha_x^n(m))+F(x,\mu_x^{n,-}(m))
+\alpha_x^n(m)\cdot q_x^n(m)\big\}\notag\\
&-\sum_xm_x\alpha_x^n(m)\cdot\bar p_x
-{\sum_x\bar m_xE_x^n(m)}\notag\\
={}&\sum_x(\bar m_x-m_x)
\big\{f(x,\alpha_x^n(m))+F(x,m)\big\}\notag\\
&+\sum_x\bar m_x\alpha_x^n(m)\cdot q_x^n(m)
-\sum_xm_x\alpha_x^n(m)\cdot\bar p_x
- \sum_x\bar m_xE_x^n(m) + O(n^{-1})\notag\\
={}&\sum_xm_x
\big\{f(x,\bar a_x)-f(x,\alpha_x^n(m))
+(\bar a_x-\alpha_x^n(m))\cdot\bar p_x\big\}\notag\\
&+\sum_x\bar m_x
\big\{f(x,\alpha_x^n(m))-f(x,\bar a_x)
+(\alpha_x^n(m)-\bar a_x)\cdot q_x^n(m)\big\}\notag\\
&-(m-\bar m)\cdot(F(m)-F(\bar m))
-{\sum_x\bar m_xE_x^n(m)}+O(n^{-1}).
\label{eq:duality-identity}
\end{align}

The first equality uses \eqref{eq:phi-representation}
and the definition of $\cL^n$ in \eqref{eq:generator}. The second substitutes
\eqref{eq:tagged}.
For the third, we use
$$
\bar\ell^n(m)=\sum_xm_x
\{f(x,\alpha_x^n(m))+F(x,\mu_x^{n,-}(m))\}
$$
and replace $F(x,\mu_x^{n,-}(m))$ by $F(x,m)$.
The resulting error is $O(n^{-1})$ by Lipschitz continuity
of $F$ and $|\mu_x^{n,-}(m)-m|\le C/n$. For the last equality, we add the identity
$$
\sum_x(m_x-\bar m_x)
\big\{f(x,\bar a_x)+F(x,\bar m)+\bar a_x\cdot\bar p_x\big\}
=\bar\rho\sum_x(m_x-\bar m_x)=0,
$$
which follows from the MFG system \eqref{eq:mfg}.
We also used $\bar m\bar a=0$ to cancel
$$
\sum_x\bar m_x\bar a_x\cdot q_x^n(m)
=(\bar m\bar a)\cdot w^n(m)=0,\qquad \sum_x\bar m_x\bar a_x\cdot\bar p_x
=(\bar m\bar a)\cdot\bar u=0.
$$

Next, we use the identity \eqref{eq:duality-identity} to derive
\begin{equation}\label{eq:phi-intermediate}
(\cL^n\Phi)(m)
\le-c\cA^n(m)+\sum_x\bar m_x\sum_{z\ne x}
(\bar a_{xz}-\alpha_{xz}^n(m))\cdot\big(\delta_{xz}\bar v^n(m)+\delta_{xz}w_z^n(m)\big)
-\sum_x\bar m_xE_x^n(m)+C/n.
\end{equation}
Indeed, the first sum in \eqref{eq:duality-identity} is at most
$-c\cA^n(m)$ by \eqref{eq:reference-gap}, and the term
involving $F(m)-F(\bar m)$ is nonpositive by monotonicity, see assumption~\ref{asm:monotonicity}.
For the second sum, $\alpha_x^n(m)$ minimizes
$a\mapsto f(x,a)+a\cdot p_x^n(m)$ over $A_x$, so that
\begin{align*}
&f(x,\alpha_x^n(m))-f(x,\bar a_x)
+(\alpha_x^n(m)-\bar a_x)\cdot q_x^n(m)\le
(\bar a_x-\alpha_x^n(m))\cdot
\big(p_x^n(m)-q_x^n(m)\big).
\end{align*}
Substituting the expression for $p_x^n-q_x^n$ from
\eqref{eq:pq-increments} yields the upper bound above.

We continue to estimate the terms involving $\bar v^n$ in \eqref{eq:phi-intermediate}.
For every $\varepsilon>0$,
$$
\sum_x\bar m_x\sum_{z\ne x}
|\bar a_{xz}-\alpha_{xz}^n(m)|\,|\delta_{xz}\bar v^n(m)|\le
\varepsilon\cA^n(m)
+C_\varepsilon\sum_x\sum_{z\ne x}
\chi(\delta_{xz}\bar v^n(m))\le
\varepsilon\cA^n(m)
+\frac{C_\varepsilon}{n}\cK^n(m).
$$
Indeed, for $|\delta_{xz}\bar v^n(m)|\le1$, Young's inequality and
$m_x\ge\delta$ yield
\begin{align*}
|\bar a_{xz}-\alpha_{xz}^n(m)|\,|\delta_{xz}\bar v^n(m)|
&\le\varepsilon m_x|\bar a_{xz}-\alpha_{xz}^n(m)|^2
+C_\varepsilon|\delta_{xz}\bar v^n(m)|^2.
\end{align*}
For $|\delta_{xz}\bar v^n(m)|>1$, boundedness of the rates yields
$$
|\bar a_{xz}-\alpha_{xz}^n(m)|\,|\delta_{xz}\bar v^n(m)|
\le(a_u-a_l)|\delta_{xz}\bar v^n(m)|.
$$
Multiplying these bounds by $\bar m_x$, summing over $x$ and
$z\ne x$, and using $\bar m_x\le1$ and the definition of $\chi$
in \eqref{eq:k-definition} proves the first inequality.
The second follows from \eqref{eq:k-definition} and
$\lambda_{xz}^n(m)/n\ge\delta a_l$.

\medskip
We finally estimate the terms involving $w^n$ and $E_x^n$:
\begin{align*}
\Big|\sum_x\bar m_xE_x^n(m)\Big|
+\Big|\sum_x\bar m_x\sum_{z\ne x}
(\bar a_{xz}-\alpha_{xz}^n(m))\delta_{xz}w_z^n(m)\Big| &\le
C\Big(\sum_{x,y}\sum_{z\ne y}
|\delta_{yz}w_x^n(m)|^2\Big)^{1/2}\\
&\le C\sqrt{\cG(m)/n}+C/n.
\end{align*}
Indeed, the first inequality follows from the definition of $E_x^n$ in
\eqref{eq:tagged-error}, boundedness of the rates, and Cauchy--Schwarz.
The second is \eqref{eq:w-increments}.

Choosing $\varepsilon$ sufficiently small and combining these
estimates shows
\begin{equation}\label{eq:phi-drift-bound}
(\cL^n\Phi)(m)
\le-c\cA^n(m)+\frac Cn\cK^n(m)
+C\sqrt{\cG(m)/n}+C/n,
\qquad m\in I_\delta\cap\cP^n.
\end{equation}

\emph{Step 2. Conclusion.}
Recall $\Psi^n$ from \eqref{eq:auxiliary-function}. Since $\cL^n\Psi^n$ and $\Gamma^n(\Psi^n)$ do not depend on $C_*$,
we may choose $C_*$ at the end of the proof.
For $m\in I_\delta\cap\cP^n$,
\begin{align*}
(\cL^n\Psi^n)(m)
&=(\cL^n\Phi)(m)
+\alpha_0\big(\cL^n(Q(\,\cdot-\bar m))\big)(m)
-\beta_0(\cL^n\cH)(m)\\
&\le-(c-C\alpha_0-C\beta_0)\cA^n(m)
-(c\alpha_0-C\beta_0)|m-\bar m|^2\\
&\quad-\frac{\beta_0}{2}\cG(m)
+C\sqrt{\cG(m)/n}
+\frac Cn\cK^n(m)
+\frac{C(1+\alpha_0+\beta_0)}n.
\end{align*}
The inequality uses the upper bounds for $\cL^n\Phi$ in
\eqref{eq:phi-drift-bound} and $\cL^n(Q(\,\cdot-\bar m))$ in \eqref{eq:q-bounds},
and the lower bound for $\cL^n\cH$ in \eqref{eq:h-bounds}, together with the definition $\cD^n(m)=\cA^n(m)+|m-\bar m|^2$.

First choose $\alpha_0>0$ so that $c-C\alpha_0>0$.
Then choose $\beta_0>0$ sufficiently small such that both 
$$
c-C\alpha_0-C\beta_0
\qquad \text{and}\qquad 
c\alpha_0-C\beta_0
$$ 
are positive, and let $c_1>0$ denote their minimum.
Young's inequality implies
$$
C\sqrt{\cG(m)/n}\le\frac{\beta_0}{4}\cG(m)+C/n.
$$
Consequently,
$$
(\cL^n\Psi^n)(m)
\le-c_1\cD^n(m)-\frac{\beta_0}{4}\cG(m)
+\frac Cn\cK^n(m)+C/n.
$$

We next bound $\Gamma^n(\Psi^n)$. 
For $y\ne z$, the definition of $\Psi^n$ implies
$$
\delta_{yz}\Psi^n(m)
=\delta_{yz}\Phi(m)
+\alpha_0\delta_{yz}\big(Q(\,\cdot-\bar m)\big)(m)
-\beta_0\delta_{yz}\cH(m).
$$
Applying the elementary inequality $|r_1+r_2+r_3|^2\le3(|r_1|^2+|r_2|^2+|r_3|^2)$
to this expression leads to
\begin{align*}
\Gamma^n(\Psi^n)(m)
&=\sum_y\sum_{z\ne y}\lambda_{yz}^n(m)
|\delta_{yz}\Psi^n(m)|^2\\
&\le3\sum_y\sum_{z\ne y}\lambda_{yz}^n(m)
\Bigl(
|\delta_{yz}\Phi(m)|^2
+\alpha_0^2\big|\delta_{yz}(Q(\,\cdot-\bar m))(m)\big|^2
+\beta_0^2|\delta_{yz}\cH(m)|^2
\Bigr)\\
&=3\Gamma^n(\Phi)(m)
+3\alpha_0^2\Gamma^n\big(Q(\,\cdot-\bar m)\big)(m)
+3\beta_0^2\Gamma^n(\cH)(m)\\
&\le C\cG(m)+C/n.
\end{align*}
The last inequality uses the bounds for these three quantities
in \eqref{eq:phi-jump-bound}, \eqref{eq:q-bounds}, and \eqref{eq:h-jump-bound},
respectively.

For sufficiently small $c_0>0$, the two preceding estimates imply
$$
(\cL^n\Psi^n)(m)+c_0\Gamma^n(\Psi^n)(m)
\le-c_1\cD^n(m)+\frac Cn\cK^n(m)+C/n.
$$
Finally, the bound on $w^{n,i}$ in \eqref{eq:relative-value-bounds} and the
expressions \eqref{eq:phi-representation},
\eqref{eq:population-quadratic}, and
\eqref{eq:centered-error-functions} show that
$\Phi$, $Q(\,\cdot-\bar m)$, and $\cH$ are bounded
on $\cP^n$, uniformly in $n$.
Choose fixed constants $C_*,C_\Psi>0$ such that
$$
0\le\Psi^n(m)\le C_\Psi,
\qquad m\in\cP^n.
$$
Hence $\Psi^n$ satisfies
\eqref{eq:corrector}.
\end{proof}

\subsection[Local comparison of average relative values]
{Comparison of $\bar v^n$ near $\bar m$}\label{ssec:local-comparison}

\begin{Lem}\label{lem:local-comparison}
There exist a constant $C>0$ and a
neighborhood $U$ of $\bar m$ in $\cP$ such that every point of $U$ has strictly positive entries and, for every $n\ge2$,
\begin{equation}\label{eq:modulus}
|\bar v^n(m)-\bar v^n(\nu)|
\le C(1+n|m-\nu|),
\qquad \forall m,\nu\in U\cap\cP^n.
\end{equation}
\end{Lem}

\begin{proof}
\emph{Step 1. Construction of $q^\nu$.} Let $n\ge2$ and $\nu\in U\cap\cP^n$ be given. 
For $x\ne y$, set
$$
q^\nu_{xy}:=\frac{\bar m_x}{\nu_x}\bar a_{xy}.
$$
Since
$\bar m\bar a=0$, we have $\nu q^\nu=0$.
The formula for $q^\nu_{xy}$ defines a continuous function of $\nu$
near $\bar m$. Since $q^{\bar m}_{xy}=\bar a_{xy}\in(a_l,a_u)$
by Lemma~\ref{lem:reference-estimates}, we may choose a neighborhood
$U$ of $\bar m$ and $\eta>0$ such that, for every $\nu\in U$,
\begin{align}\label{eq:q-eta}
a_l+\frac{\eta}{2}
\le q^\nu_{xy}\le
a_u-\frac{\eta}{2}
\quad \text{for}\, x\ne y.
\end{align}
Reducing $U$ further if necessary, we can ensure
\begin{equation}\label{eq:target-mass-bound}
\nu_x\ge\frac12\min_{y\in[d]}\bar m_y>0,
\qquad \forall x\in[d],\, \nu\in U.
\end{equation}

\medskip
\emph{Step 2. Construction of $b^\nu$.}
For $\nu \in U$, define $R_\nu:\R^d\to[0,\infty)$ by
\begin{equation}\label{eq:weighted-distance}
R_\nu(z):=\Big(\sum_x\frac{z_x^2}{\nu_x}\Big)^{1/2}.
\end{equation}
In this step, we construct a rate matrix $b^\nu:\cP\to\R^{d\times d}$ with
$b^\nu_{xy}(m)\in[a_l,a_u]$ for $x\ne y$, such that
\begin{equation}\label{eq:distance-drift}
\mathrm{D}R_\nu(m-\nu)[mb^\nu(m)]
\le-\vartheta,
\qquad m\in\cP\setminus\{\nu\},
\end{equation}
for a constant $\vartheta>0$ independent of $\nu\in U$.

Since $R_\nu$ is differentiable away from zero, we may define
$s^\nu:\cP\setminus\{\nu\}\to\R^d$ by
\begin{equation}\label{eq:distance-gradient}
s^\nu(m):=\nabla R_\nu(m-\nu),
\qquad
s_x^\nu(m)=\frac{m_x-\nu_x}{\nu_xR_\nu(m-\nu)}.
\end{equation}
We directly check that
\begin{equation}\label{eq:distance-gradient-properties}
\sum_x\nu_xs_x^\nu(m)=0,\qquad
\sum_x\nu_x(s_x^\nu(m))^2=1,\qquad
|s_x^\nu(m)|\le\frac1{\sqrt{\nu_x}}\le C.
\end{equation}
Indeed, the first identity uses $\sum_x(m_x-\nu_x)=0$.
The second follows from the definition of $R_\nu$.
The last bound follows from the second identity in \eqref{eq:distance-gradient-properties} and
\eqref{eq:target-mass-bound}.

For $m\ne\nu$, set
$$
b_{xy}^\nu(m):=q^\nu_{xy}
+\vartheta(s_x^\nu(m)-s_y^\nu(m)),
\qquad x\ne y,
$$
and $b^\nu(\nu):=q^\nu$.
Using the bound in \eqref{eq:distance-gradient-properties},
we choose $\vartheta>0$ sufficiently small so that
$$
|b_{xy}^\nu(m)-q^\nu_{xy}|
\le2C\vartheta\le\eta/2.
$$
Together with \eqref{eq:q-eta}, this implies
$a_l\le b_{xy}^\nu(m)\le a_u$ for every $x\ne y$.
The same bounds hold at $m=\nu$. We now show \eqref{eq:distance-drift}.
The calculation in \eqref{eq:weighted}, applied to $R_\nu^2$
with $(\bar m,\bar a)$ replaced by $(\nu,q^\nu)$, and the
chain rule yield
$$
\mathrm{D}R_\nu(z)[zq^\nu]
=-\frac1{2R_\nu(z)}
\sum_x\sum_{y\ne x}\nu_xq^\nu_{xy}
\left(\frac{z_y}{\nu_y}-\frac{z_x}{\nu_x}\right)^2
\le0,
\qquad 
z\ne0,\quad\sum_xz_x=0.
$$
Since $\nu q^\nu=0$, we have $mq^\nu=(m-\nu)q^\nu$, and hence
$$
\mathrm{D}R_\nu(m-\nu)[mq^\nu]\le0.
$$

For the difference between $b^\nu$ and $q^\nu$, we compute
\begin{align*}
\mathrm{D}R_\nu(m-\nu)[m(b^\nu(m)-q^\nu)]
&=\sum_xm_x\sum_{y\ne x}
\big(b_{xy}^\nu(m)-q^\nu_{xy}\big)
\big(s_y^\nu(m)-s_x^\nu(m)\big)\\
&=-\vartheta\sum_{x,y}m_x
\big(s_x^\nu(m)-s_y^\nu(m)\big)^2\\
&\le-\vartheta.
\end{align*}
Here, the first equality uses $s^\nu(m)=\nabla R_\nu(m-\nu)$
and the zero row sums of $b^\nu(m)-q^\nu$.
For the last inequality, we note that the two identities in \eqref{eq:distance-gradient-properties} imply
$$
\sum_y\big(s_x^\nu(m)-s_y^\nu(m)\big)^2
\ge\sum_y\nu_y
\big(s_x^\nu(m)-s_y^\nu(m)\big)^2=(s_x^\nu(m))^2+1\ge1.
$$
Multiplying by $m_x$ and summing over $x$ proves the last
inequality. Finally,
$$
\mathrm{D}R_\nu(m-\nu)[mb^\nu(m)]
=\mathrm{D}R_\nu(m-\nu)[mq^\nu]
+\mathrm{D}R_\nu(m-\nu)[m(b^\nu(m)-q^\nu)] \le-\vartheta,
$$
which shows \eqref{eq:distance-drift}.

\emph{Step 3. Bound for $\cL^{n,b^\nu}D_\nu^n$.}
For rates $\beta_{xy}:\cP^n\to[a_l,a_u]$, $x\ne y$,
let $\cL^{n,\beta}$ denote the generator in \eqref{eq:generator}
with $\alpha_{xy}^n(m)$ in \eqref{eq:overview-jump-data} replaced by $\beta_{xy}(m)$.
Define $D_\nu^n:\cP^n\to[0,\infty)$ by
\begin{equation}\label{eq:scaled-distance}
D_\nu^n(m):=nR_\nu(m-\nu).
\end{equation}
In this step, we show that
\begin{equation}\label{eq:scaled-distance-generator}
(\cL^{n,b^\nu}D_\nu^n)(m)
\le-\vartheta n+\frac{Cn}{D_\nu^n(m)},
\qquad m\in\cP^n\setminus\{\nu\}.
\end{equation}

We fix $m\in\cP^n\setminus\{\nu\}$ and $x\ne y$ with $m_x>0$.
The definitions in \eqref{eq:distance-gradient} and
\eqref{eq:scaled-distance} imply
\begin{align*}
D_\nu^n \left(m+\frac{e_y-e_x}{n}\right)^2
&=D_\nu^n(m)^2
+2n\left(\frac{m_y-\nu_y}{\nu_y}
-\frac{m_x-\nu_x}{\nu_x}\right)
+\frac1{\nu_x}+\frac1{\nu_y}\\
&=D_\nu^n(m)^2
+2D_\nu^n(m)\big(s_y^\nu(m)-s_x^\nu(m)\big)
+\frac1{\nu_x}+\frac1{\nu_y}.
\end{align*}
Since $D_\nu^n(m)>0$, applying
$\sqrt{1+t}\le1+t/2$ to this yields
\begin{align*}
D_\nu^n \left(m+\frac{e_y-e_x}{n}\right)-D_\nu^n(m)
&\le s_y^\nu(m)-s_x^\nu(m)
+\frac{1}{2D_\nu^n(m)}
\left(\frac1{\nu_x}+\frac1{\nu_y}\right)\\
&\le s_y^\nu(m)-s_x^\nu(m)+\frac{C}{D_\nu^n(m)}.
\end{align*}
The last bound uses \eqref{eq:target-mass-bound}.

Multiplying this by $nm_xb^\nu_{xy}(m)$ and summing over $x$ and $y\ne x$ leads to
\begin{align*}
(\cL^{n,b^\nu}D_\nu^n)(m)
&\le\sum_{x}\sum_{y\ne x}
nm_xb^\nu_{xy}(m)
\left(s_y^\nu(m)-s_x^\nu(m)+\frac{C}{D_\nu^n(m)}\right)\\
&\le n\,s^\nu(m)\cdot\big(mb^\nu(m)\big)
+\frac{Cn}{D_\nu^n(m)}\\
&=n\mathrm{D}R_\nu(m-\nu)[mb^\nu(m)]
+\frac{Cn}{D_\nu^n(m)}\\
&\le-\vartheta n+\frac{Cn}{D_\nu^n(m)}.
\end{align*}
The second inequality uses the fact that rows of $b^\nu(m)$ sum to zero and
$$
\sum_{x}\sum_{y\ne x}nm_xb^\nu_{xy}(m)
\le n(d-1)a_u.
$$
The equality uses \eqref{eq:distance-gradient},
and the last inequality is \eqref{eq:distance-drift}.

\medskip
\emph{Step 4. Lower bound for $\cL^{n,\beta}\bar v^n$.}
We first show that, for every choice of rates
$\beta_{xy}:\cP^n\to[a_l,a_u]$, $x\ne y$, we have
\begin{equation}\label{eq:comparison-drift}
(\cL^{n,\beta}\bar v^n)(m)\ge-Cn,
\qquad m\in\cP^n.
\end{equation}

Fix $\boldsymbol{x}\in[d]^n$, set $m=m^n(\boldsymbol{x})$,
and let $i\in[n]$. Recall $M_0$ from \eqref{eq:selected-bounds}. For every
$\zeta^i\in\{a_l,a_u\}^{d-1}$, we have, by optimality of
$\alpha^{n,i}(\boldsymbol{x})$ in \eqref{eq:nash},
\begin{align*}
\big(\zeta^i-\alpha^{n,i}(\boldsymbol{x})\big)
\cdot\Delta^iv^{n,i}(\boldsymbol{x})
&\ge f\big(x_i,\alpha^{n,i}(\boldsymbol{x})\big)
-f(x_i,\zeta^i)\\
&\ge-2M_0.
\end{align*}
Since $v^{n,i}=\bar v^n\circ m^n+w^{n,i}$, it follows that
$$
(\zeta^i-\alpha^{n,i}(\boldsymbol{x}))
\cdot\Delta^i(\bar v^n\circ m^n)(\boldsymbol{x})\ge
-2M_0 -|\zeta^i-\alpha^{n,i}(\boldsymbol{x})|\,
|\Delta^iw^{n,i}(\boldsymbol{x})|
\ge-C.
$$
The last inequality uses boundedness of the rates and
\eqref{eq:relative-value-bounds}, which bounds every component of
$\Delta^iw^{n,i}(\boldsymbol{x})$.
Since the left-hand side is affine in $\zeta^i$, the lower bound
extends from the vertices of $A_{x_i}$ to all of $A_{x_i}$.

Taking $\zeta^i=(\beta_{x_i z}(m))_{z\ne x_i}$ and summing
over players shows
\begin{align*}
(\cL^{n,\beta}\bar v^n)(m)
&=(\cL^n\bar v^n)(m)+\sum_{i=1}^n\sum_{z\ne x_i}
\big(\beta_{x_i z}(m)-\alpha_z^{n,i}(\boldsymbol{x})\big)
\delta_{x_i z}\bar v^n(m)\ge-C-Cn\ge-Cn.
\end{align*}
The equality follows from \eqref{eq:generator} and
$\Delta^i(\bar v^n\circ m^n)(\boldsymbol{x})
=(\delta_{x_i z}\bar v^n(m))_{z\ne x_i}$.
The first inequality uses 
$(\cL^n\bar v^n)(m)\ge-C$ from \eqref{eq:relative-value-bounds}.

\medskip
\emph{Step 5. Proof of \eqref{eq:modulus}.}
Fix $\nu\in U\cap\cP^n$ and, for $A>0$, set
$\varphi:=\bar v^n-AD_\nu^n$. Using $D_\nu^n(\nu)=0$ and $D^n_\nu(m)\le Cn|m-\nu|$ by \eqref{eq:target-mass-bound}, it suffices
to show that, for some $A,C>0$ independent of $n$ and $\nu$,
$$
\max_{m\in\cP^n}\varphi(m)\le \varphi(\nu)+C.
$$

We first show that any maximizer $m_*$ of $\varphi$ satisfies
$D_\nu^n(m_*)\le K$ for some constant $K$ independent of
$n$ and $\nu$.
By \eqref{eq:scaled-distance-generator}, there exists $K>0$
such that
$$
\cL^{n,b^\nu}D_\nu^n\le-\vartheta n/2
\qquad\text{on }\{D_\nu^n>K\}.
$$
Together with \eqref{eq:comparison-drift}, this allows us to
choose $A$ sufficiently large that
$$
\cL^{n,b^\nu}\varphi\ge -Cn+A\vartheta n/2>0
\qquad\text{on }\{D_\nu^n>K\}.
$$
Let $m_*$ maximize $\varphi$ over $\cP^n$. Then, since
$(\cL^{n,b^\nu}\varphi)(m_*)\le0$, we have $D_\nu^n(m_*)\le K$. 

Next, this bound implies that we can reach
$\nu$ from $m_*$ in at most $K/2$ jumps. Indeed, starting at $m_*$, move one player
at a time from a state $x$ with $m_x>\nu_x$ to a state $y$
with $m_y<\nu_y$, where $m$ denotes the current empirical
distribution. Each jump reduces $n\sum_x|m_x-\nu_x|$ by two, so the
number of jumps needed to reach $\nu$ is
$$
\frac n2 \sum_x|(m_*)_x-\nu_x|
\le\frac12 D_\nu^n(m_*)\le\frac K2,
$$
where the first inequality follows from Cauchy--Schwarz.
Moreover, by \eqref{eq:target-mass-bound}, each such jump
from $m$ to $m'$ has rate
$$
nm_xb^\nu_{xy}(m)\ge n\nu_xa_l\ge cn.
$$

It remains to compare the values of $\varphi$ along this path.
To this end, we first derive a lower bound for
$\cL^{n,b^\nu}\varphi$.
By the triangle inequality and \eqref{eq:target-mass-bound},
each jump from $x$ to $y$ changes $D_\nu^n$ by at most
$$
R_\nu(e_y-e_x)
=\left(\frac1{\nu_x}+\frac1{\nu_y}\right)^{1/2}\le C.
$$
Since the total jump rate is at most $n(d-1)a_u$, we have
$|\cL^{n,b^\nu}D_\nu^n|\le Cn$. Hence,
\eqref{eq:comparison-drift} yields
$$
\cL^{n,b^\nu}\varphi
=\cL^{n,b^\nu}\bar v^n-A\cL^{n,b^\nu}D_\nu^n
\ge-Cn\qquad\text{on }\cP^n.
$$

Now set $g:=\varphi(m_*)-\varphi$, fix $m\in\cP^n$ and $x,y\in[d]$ such that $m_x>\nu_x$ and
$m_y<\nu_y$, and set $m':=m+(e_y-e_x)/n$.
Using $g\ge0$, the definition of the generator yields
$$
cn\,g(m')
\le(\cL^{n,b^\nu}g)(m)+n(d-1)a_u g(m)
\le Cn(1+g(m)).
$$
Starting from $g(m_*)=0$ and iterating this inequality at
most $K/2$ times yields
$$
\varphi(m_*)-\varphi(\nu)=g(\nu)\le C.
$$

Consequently, for every $m\in U\cap\cP^n$,
$$
\bar v^n(m)-\bar v^n(\nu)
=AD_\nu^n(m)+\varphi(m)-\varphi(\nu)
\le AD_\nu^n(m)+C
\le Cn|m-\nu|+C,
$$
where the last inequality follows from
\eqref{eq:target-mass-bound}. Interchanging $m$ and $\nu$
yields \eqref{eq:modulus}.
\end{proof}

\section{Proofs}\label{sec:quantitative-proofs}

In this section, we prove Propositions~\ref{prop:cost-estimate},~\ref{prop:oscillation-estimate}, and~\ref{prop:stationary-estimate}, which we have shown in Section~\ref{ssec:key-estimates} to imply our main result in Theorem~\ref{thm:main}. We also establish the sharpness result recorded in Proposition~\ref{prop:sharpness} and present the proofs of the two corollaries~\ref{cor:relative-values} and~\ref{cor:stationary-chaos}.

\subsection{Proof of Proposition~\ref{prop:cost-estimate}}\label{ssec:cost-proof}

Set $\bar v_+^n:=\max \bar v^n$, $\bar v_-^n:=\min \bar v^n$, and, for $s\in\{+1,-1\}$, define
\begin{equation}\label{eq:z-definition}
Z_s^n(m):=
\exp\left(\frac{s(\bar v^n(m)-\bar v_s^n)}{\sqrt n}-\kappa\Psi^n(m)\right),
\end{equation}
where $\kappa>0$ is chosen below. For later use, we note that $0<Z_s^n\le1$.

The proof proceeds in three steps. In the first step, we provide a  lower bound for $\cL^nZ_s^n$ away from the boundary:
\begin{equation}\label{eq:interior-generator-bound}
\cL^nZ_s^n\ge
Z_s^n\left(
\frac{s(\rho^n-\bar\rho)}{\sqrt n}
+c\cD^n-\frac Cn
\right)
\quad\text{on }I_\delta\cap\cP^n.
\end{equation}
In Step 2, we provide the following weaker bound for $\cL^nZ_s^n$, which, however, holds on all of $\cP^n$:
\begin{align}\label{eq:global-generator-bound}
\cL^nZ_s^n\ge -Cn \quad\text{on } \cP^n.
\end{align}
Finally, in Step 3, we use the maximum principle to conclude.

\medskip
\emph{Step 1. Proof of \eqref{eq:interior-generator-bound}.}
Define $\varphi:\R\to[0,\infty)$ by $\varphi(t):=e^t-1-t$ and recall $\chi(t)=\min\{t^2,|t|\}$. The elementary inequalities
$$
\varphi(t)\ge c\chi(t),\qquad
\chi(a+b)\le2\chi(a)+2\chi(b),\qquad \chi(b)\le b^2
$$
imply $\varphi(a-b)\ge c'\chi(a)-Cb^2$ for every real $a,b$.
Also, we directly check $\chi(t/\sqrt n)\ge\chi(t)/n$. Applying these with
$$
a=\frac{s\delta_{yz}\bar v^n}{\sqrt n},\qquad \text{and}\qquad b=\kappa\delta_{yz}\Psi^n,
$$
and expanding the jumps of $Z_s^n$ using \eqref{eq:generator} yields
\begin{align*}
\frac{\cL^nZ_s^n}{Z_s^n}
&=\frac{s\cL^n\bar v^n}{\sqrt n}-\kappa\cL^n\Psi^n
+\sum_{y,z\ne y}\lambda_{yz}^n
\varphi\left(\frac{s\delta_{yz}\bar v^n}{\sqrt n}
-\kappa\delta_{yz}\Psi^n\right)\\
&\ge\frac{s\cL^n\bar v^n}{\sqrt n}-\kappa\cL^n\Psi^n
+\frac{c'}n\cK^n-C\kappa^2\Gamma^n(\Psi^n).
\end{align*}

Using \eqref{eq:corrector} from Lemma~\ref{lem:corrector},
the preceding estimate yields
\begin{align*}
\frac{\cL^nZ_s^n}{Z_s^n}
&\ge \frac{s\cL^n\bar v^n}{\sqrt n}
+\kappa c\cD^n
+(\kappa c_0-C\kappa^2)\Gamma^n(\Psi^n)+\frac{c'-C\kappa}{n}\cK^n-\frac{C\kappa}{n}
\qquad\text{on }I_\delta\cap\cP^n.
\end{align*}
For sufficiently small $\kappa>0$, the terms involving
$\Gamma^n(\Psi^n)$ and $\cK^n$ are nonnegative.
Discarding them shows
$$
\frac{\cL^nZ_s^n}{Z_s^n}
\ge \frac{s\cL^n\bar v^n}{\sqrt n}
+c_1\cD^n-\frac{C_1}{n}
\qquad\text{on }I_\delta \cap\cP^n,
$$
for some constants $c_1,C_1>0$.
Using \eqref{eq:averaged-nash},
$$
\cL^n\bar v^n
=(\rho^n-\bar\rho)-(\bar\ell^n-\bar\rho).
$$
Since $s\in\{-1,1\}$ and
$|\bar\ell^n-\bar\rho|\le C_0\sqrt{\cD^n}+C_0/n$ by \eqref{eq:residual} in Lemma~\ref{lem:preliminary},
$$
-\frac{s(\bar\ell^n-\bar\rho)}{\sqrt n}
\ge
-\frac{|\bar\ell^n-\bar\rho|}{\sqrt n}
\ge
-C_0\sqrt{\frac{\cD^n}{n}}-\frac{C_0}{n^{3/2}}.
$$
Combining the last three displays and using $n^{-3/2}\le n^{-1}$, we obtain
$$
\frac{\cL^nZ_s^n}{Z_s^n}
\ge
\frac{s(\rho^n-\bar\rho)}{\sqrt n}
+c_1\cD^n
-C_0\sqrt{\frac{\cD^n}{n}}
-\frac{C_1+C_0}{n},\qquad \text{on}\ I_\delta\cap\cP^n.
$$
Young's inequality $uv\le(u^2+v^2)/2$,
applied with $u=\sqrt{c_1\cD^n}$ and $ v=C_0/\sqrt{c_1n}$ yields
$$
C_0\sqrt{\frac{\cD^n}{n}}
\le
\frac{c_1}{2}\cD^n+\frac{C_0^2}{2c_1n} \quad\text{and consequently}\quad
c_1\cD^n-C_0\sqrt{\frac{\cD^n}{n}}
\ge
\frac{c_1}{2}\cD^n-\frac{C_0^2}{2c_1n}.
$$
Thus half of the positive squared error term remains, while the
additional error is of order $1/n$. Substitution yields
$$
\frac{\cL^nZ_s^n}{Z_s^n}
\ge
\frac{s(\rho^n-\bar\rho)}{\sqrt n}
+\frac{c_1}{2}\cD^n
-\frac{C_1+C_0+C_0^2/(2c_1)}{n}.
$$
Renaming the constants and multiplying by $Z_s^n>0$ proves \eqref{eq:interior-generator-bound}.

\medskip
\emph{Step 2. Proof of \eqref{eq:global-generator-bound}.}
Using first $Z_s^n\ge0$, and then $Z_s^n\le1$, we get,
for every $m\in\cP^n$,
\begin{align*}
\cL^nZ_s^n(m)
&=\sum_{y:m_y>0}\sum_{z\ne y}nm_y \alpha_{yz}^n(m)
\Big[
Z_s^n \Big(m+\frac{e_z-e_y}{n}\Big)-Z_s^n(m)
\Big]\\
&\ge -Z_s^n(m)
\sum_{y:m_y>0}\sum_{z\ne y}nm_y \alpha_{yz}^n(m)\\
&\ge- n(d-1)a_u.
\end{align*}

\medskip \emph{Step 3.}
Fix a sign $s\in\{+1,-1\}$ throughout the following argument.
Let $\sfP_t^n:=e^{t\cL^n}$, $t\ge0$, be defined by
$$
\sfP_t^nf:\cP^n\to\R,\qquad (\sfP_t^nf)(m)=\E_m[f(M_t^n)]
$$
for $f:\cP^n\to\R$.
Let  
$$
m_s^{0,n}\in\argmax_{m\in\cP^n}\, (\sfP_1^n Z_s^n)(m).
$$
Such a maximizer exists because $\cP^n$ is finite.
Then, for every feasible jump from $m_s^{0,n}$ to
$m'=m_s^{0,n}+(e_z-e_y)/n$, maximality gives
$$
(\sfP_1^nZ_s^n)(m')-(\sfP_1^nZ_s^n)(m_s^{0,n})\le0.
$$
This shows that
\begin{align*}
\cL^n(\sfP_1^nZ_s^n)(m_s^{0,n})
&=\sum_{y:(m_s^{0,n})_y>0}\, \sum_{z\ne y}
\lambda_{yz}^n(m_s^{0,n})
\Big[
(\sfP_1^nZ_s^n) \Big(m_s^{0,n}+\frac{e_z-e_y}{n}\Big)
-(\sfP_1^nZ_s^n)(m_s^{0,n})
\Big]\le0.
\end{align*}

Moreover, $\cL^n$ is a finite matrix and therefore commutes
with its exponential:
$$
\cL^n\sfP_1^n
=\cL^ne^{\cL^n}
=e^{\cL^n}\cL^n
=\sfP_1^n\cL^n.
$$
Consequently,
\begin{equation}\label{eq:semigroup-maximum}
0\ge
\cL^n(\sfP_1^nZ_s^n)(m_s^{0,n})
=
\sfP_1^n(\cL^nZ_s^n)(m_s^{0,n})
=
\E_{m_s^{0,n}} \left[\cL^nZ_s^n(M_1^n)\right].
\end{equation}

We next show that $\sfP_1^nZ_s^n(m_s^{0,n})\ge b_*$ {for some} $b_*>0$. First, Dynkin's formula and \eqref{eq:relative-value-bounds} in
Lemma~\ref{lem:preliminary} imply, for every $m\in\cP^n$,
$$
|(\sfP_1^n\bar v^n)(m)-\bar v^n(m)|
=\Big|\int_0^1(\sfP_t^n\cL^n\bar v^n)(m)\,\dt\Big|\le\int_0^1
(\sfP_t^n|\cL^n\bar v^n|)(m)\,\dt
\le C.
$$
Next, choose $\xi_s^n\in\cP^n$ satisfying
$\bar v^n(\xi_s^n)=\bar v_s^n$, i.e.~$\xi_+^n$ maximizes $\bar v^n$ and $\xi_-^n$ minimizes it.
The preceding bound implies
$$
s((\sfP_1^n\bar v^n)(\xi_s^n)-\bar v_s^n)
\ge-C.
$$

Finally, the definition \eqref{eq:z-definition} and the bound
$\Psi^n\le C_\Psi$ in \eqref{eq:corrector} yield
\begin{align*}
(\sfP_1^nZ_s^n)(\xi_s^n)
&\ge e^{-\kappa C_\Psi}
\E_{\xi_s^n} \Big[
\exp \Big(
\frac{s(\bar v^n(M_1^n)-\bar v_s^n)}{\sqrt n}
\Big)\Big]\\
&\ge
\exp \Big(
\frac{s((\sfP_1^n\bar v^n)(\xi_s^n)-\bar v_s^n)}
{\sqrt n}
-\kappa C_\Psi
\Big)\\
&\ge e^{-C/\sqrt n-\kappa C_\Psi}
\ge e^{-C-\kappa C_\Psi}=:b_*>0.
\end{align*}
The second inequality is Jensen's inequality, and the third
uses the bound at $\xi_s^n$ established above.

Next, for the process started at $m_s^{0,n}$, set
$$
A_s^n:=\E_{m_s^{0,n}} 
[Z_s^n(M_1^n)\one_{I_\delta}(M_1^n)],\qquad
B_s^n:=\E_{m_s^{0,n}} 
[Z_s^n(M_1^n)\cD^n(M_1^n)\one_{I_\delta}(M_1^n)].
$$
Since $0<Z_s^n\le1$ and $\cD^n\ge0$, we have
$0\le A_s^n\le1$ and $B_s^n\ge0$.
We first show that $A_s^n$ is bounded away from zero. The time-one occupancy estimate in
Lemma~\ref{lem:occupancy} yields
\begin{equation}\label{eq:occupancy}
\P_{m_s^{0,n}}(M_1^n\notin I_\delta)\le Ce^{-cn}.
\end{equation}
Since $0<Z_s^n\le1$, the contribution to its expectation
from outside $I_\delta$ is at most this probability. Therefore, 
\begin{align*}
A_s^n
&=\sfP_1^nZ_s^n(m_s^{0,n})
-\E_{m_s^{0,n}} 
[Z_s^n(M_1^n)\one_{I_\delta^c}(M_1^n)]\ge b_*-Ce^{-cn}
\ge b_*/2
\end{align*}
for sufficiently large $n$.

Next, let us split the expectation
$\E_{m_s^{0,n}}[(\cL^nZ_s^n)(M_1^n)]$
in \eqref{eq:semigroup-maximum} according to whether
$M_1^n\in I_\delta$ or $M_1^n\in I_\delta^c$.
From \eqref{eq:interior-generator-bound}  and \eqref{eq:global-generator-bound}, we have 
\begin{align*}
\E_{m_s^{0,n}}[\cL^nZ_s^n(M_1^n)]
&=\E_{m_s^{0,n}} 
[\cL^nZ_s^n(M_1^n)\one_{I_\delta}(M_1^n)]+\E_{m_s^{0,n}} 
[\cL^nZ_s^n(M_1^n)\one_{I_\delta^c}(M_1^n)]\\
&\ge
\left(\frac{s(\rho^n-\bar\rho)}{\sqrt n}-\frac Cn\right)A_s^n+cB_s^n
-Cn\,\P_{m_s^{0,n}}(M_1^n\notin I_\delta).
\end{align*}
The expectation on the left is nonpositive by
\eqref{eq:semigroup-maximum}. Applying \eqref{eq:occupancy} therefore shows
\begin{equation}\label{eq:weighted-cost-bound}
0\ge
\left(\frac{s(\rho^n-\bar\rho)}{\sqrt n}-\frac Cn\right)A_s^n
+cB_s^n-Cne^{-cn}.
\end{equation}

To obtain the desired cost estimate \eqref{eq:cost-estimate}, rearrange \eqref{eq:weighted-cost-bound}
and discard the nonnegative term $cB_s^n$ to arrive at
$$
\frac{s(\rho^n-\bar\rho)}{\sqrt n} A_s^n
\le \frac Cn A_s^n+Cne^{-cn}.
$$ 
We may divide by $A_s^n\ge b_*/2$, obtaining
$$
\frac{s(\rho^n-\bar\rho)}{\sqrt n}
\le\frac Cn+\frac{Cne^{-cn}}{A_s^n}
\le\frac{C}n
$$
for sufficiently large $n$. Taking $s=+1$ bounds
$\rho^n-\bar\rho$ from above, while taking $s=-1$ bounds it
from below. Hence,
$$
|\rho^n-\bar\rho|\le C/\sqrt n.
$$
This proves Proposition~\ref{prop:cost-estimate}.
\hfill\qed

\subsection{Proof of Proposition~\ref{prop:oscillation-estimate}}\label{ssec:oscillation-proof}

Recall $Z_s^n,A_s^n,B_s^n$ from
Section~\ref{ssec:cost-proof}. We first show that $B_s^n\le C/n$. This bound will allow us
to locate points where $\bar v^n$ is close to its maximum
and minimum. Using the cost estimate \eqref{eq:cost-estimate} established in the previous section,
$$
\left|\frac{s(\rho^n-\bar\rho)}{\sqrt n}\right|
\le\frac Cn,
\qquad s\in\{-1,1\}.
$$
Rearranging \eqref{eq:weighted-cost-bound} and applying this estimate,
\begin{align*}
cB_s^n
\le
\left(\frac Cn-\frac{s(\rho^n-\bar\rho)}{\sqrt n}\right)
A_s^n+Cne^{-cn}\le\frac{2C}{n}A_s^n+Cne^{-cn}\le\frac{C}n.
\end{align*}
The last inequality uses $A_s^n\le1$ and
$ne^{-cn}\le C/n$. This proves $B_s^n\le C/n$ for both signs.

Next, we find a point where simultaneously $Z_s^n$ is bounded from below and $\cD^n$
is small. 
Recall that $m_s^{0,n}\in\cP^n$ is a maximizer of
$m\mapsto\E_m[Z_s^n(M_1^n)]$, chosen in Step 3 of
Section~\ref{ssec:cost-proof}. 
For $K>0$, 
$$
\{\cD^n(M_1^n)>K/n\}\subset \{Z_s^n(M_1^n)\le(n/K)Z_s^n(M_1^n)\cD^n(M_1^n)\}
$$
since $Z_s^n\ge0$. Hence, using the upper bound on $B^n_s$ just established,
\begin{align*}
\E_{m_s^{0,n}}\left[
Z_s^n(M_1^n)\one_{\{M_1^n\in I_\delta,\ \cD^n(M_1^n)>K/n\}}
\right]
\le \frac nK\,\E_{m_s^{0,n}}\left[
Z_s^n(M_1^n)\cD^n(M_1^n)\one_{\{M_1^n\in I_\delta\}}
\right]= \frac nK B_s^n
\le \frac CK.
\end{align*}
Now, clearly the points where $Z_s^n<b_*/8$ contribute at most
$$
\E_{m_s^{0,n}}\left[
Z_s^n(M_1^n)\one_{\{M_1^n\in I_\delta,\ Z_s^n(M_1^n)<b_*/8\}}
\right]
\le\frac{b_*}{8}.
$$
Define the remaining set by
$$
G_s^n:=
\left\{m\in I_\delta\cap\cP^n:
Z_s^n(m)\ge b_*/8,\ \cD^n(m)\le K/n\right\}.
$$
Now, if $M_1^n\in I_\delta\setminus G_s^n$,
then $Z_s^n(M_1^n)<b_*/8$ or $\cD^n(M_1^n)>K/n$.
Since $Z_s^n\ge0$, we obtain
\begin{align*}
\E_{m_s^{0,n}}\left[Z_s^n(M_1^n)\one_{\{M_1^n\in G_s^n\}}\right]
&= A_s^n
-\E_{m_s^{0,n}}\left[
Z_s^n(M_1^n)\one_{\{M_1^n\in I_\delta\setminus G_s^n\}}
\right]\\
&\ge A_s^n
-\E_{m_s^{0,n}}\left[
Z_s^n(M_1^n)\one_{\{M_1^n\in I_\delta,\ \cD^n(M_1^n)>K/n\}}
\right]\\
&\qquad -\E_{m_s^{0,n}}\left[
Z_s^n(M_1^n)\one_{\{M_1^n\in I_\delta,\ Z_s^n(M_1^n)<b_*/8\}}
\right]\\
&\ge A_s^n-\frac{b_*}{8}-\frac CK\\
&\ge \frac{b_*}{2}-\frac{b_*}{8}-\frac CK.
\end{align*}
In the last inequality, we used the lower bound on $A^n_s$ established in the previous section.
Choose a fixed $K$, independent of $n$, large enough that
$C/K\le b_*/8$. The expectation on the left-hand side is then at least
$b_*/4>0$, so $G_s^n$ is nonempty. We may therefore choose $\nu_s^n\in G_s^n$, giving
$$
Z_s^n(\nu_s^n)\ge b_*/8,
\qquad
\cD^n(\nu_s^n)\le K/n.
$$
Since $|m-\bar m|^2\le\cD^n(m)$, these points satisfy
$$
|\nu_s^n-\bar m|\le\sqrt{K/n}\le C/\sqrt n.
$$
Moreover, by definition of $Z_s^n$ and using $\Psi^n\ge0$,
$$
\frac{s(\bar v^n(\nu_s^n)-\bar v_s^n)}{\sqrt n}
=\log Z_s^n(\nu_s^n)+\kappa\Psi^n(\nu_s^n)
\ge\log(b_*/8).
$$
Since  $\bar v_+^n$ is the maximum and $\bar v_-^n$ is the minimum of $m\mapsto\bar v^n(m)$, this shows that
\begin{align}\label{eq:value-gap-bound}
0\le s\big(\bar v_s^n-\bar v^n(\nu_s^n)\big)
\le\sqrt n\log(8/b_*)
\le C\sqrt n.
\end{align}

We next compare $\bar v^n(\nu_+^n)$ and $\bar v^n(\nu_-^n)$.
Let $U$ be the neighborhood supplied by Lemma~\ref{lem:local-comparison},
and choose a fixed $r>0$ such that
$$
\{m\in\cP:|m-\bar m|<r\}\subset U.
$$
Then, for sufficiently large $n\ge4K/r^2$, 
both $\nu^n_\pm$ satisfy
$|\nu_s^n-\bar m|\le r/2$ and therefore belong to $U$.
Lemma~\ref{lem:local-comparison} now shows
\begin{align*}
|\bar v^n(\nu_+^n)-\bar v^n(\nu_-^n)|
&\le Cn|\nu_+^n-\nu_-^n|+C\\
&\le Cn\big(|\nu_+^n-\bar m|
+|\nu_-^n-\bar m|\big)+C\\
&\le C\sqrt n.
\end{align*}
Combining this with \eqref{eq:value-gap-bound} yields
\begin{align*}
\operatorname{osc}(\bar v^n)
&=\bar v_+^n-\bar v_-^n\\
&\le
\big(\bar v_+^n-\bar v^n(\nu_+^n)\big)
+|\bar v^n(\nu_+^n)-\bar v^n(\nu_-^n)|
+\big(\bar v^n(\nu_-^n)-\bar v_-^n\big)\\
&\le C\sqrt n.
\end{align*}
Finally, {the decomposition} $v^{n,i}=\bar v^n+w^{n,i}$ and the uniform bound on
$w^{n,i}$ from \eqref{eq:relative-value-bounds} imply
$$
\max_{1\le i\le n}\operatorname{osc}(v^{n,i})
\le\operatorname{osc}(\bar v^n)+2\max_{1\le i\le n}\|w^{n,i}\|_\infty
\le C\sqrt n.
$$
Enlarging $C$ 
if necessary, we conclude
\begin{equation*}
\operatorname{osc}(\bar v^n)+\max_{1\le i\le n}\operatorname{osc}(v^{n,i})
\le C\sqrt n.
\end{equation*}
\hfill\qed

\subsection{Proof of Proposition~\ref{prop:stationary-estimate}}\label{ssec:stationary-proof}
We prove Proposition~\ref{prop:stationary-estimate} using the cost
and oscillation estimates from Sections~{\ref{ssec:cost-proof}}
and~{\ref{ssec:oscillation-proof}}.  Fix $s\in\{+1,-1\}$ and take $n$ sufficiently large for Propositions~\ref{prop:cost-estimate} and~\ref{prop:oscillation-estimate} to apply. Recall the definition of $Z^n_s$ from \eqref{eq:z-definition}. The oscillation estimate established above and the uniform bound $0\le \Psi^n\le C_\Psi$ from  Lemma~\ref{lem:corrector} {yield}
\begin{equation}\label{eq:stationary-z-bounds}
0<c_*\le Z_s^n\le1\qquad\text{on }\cP^n,
\end{equation}
with {$c_*$ independent} of $n$ and of the chosen sequence of equilibria. 
We use stationarity and split the expectation of
$(\cL^n Z_s^n)(M^n)$ under $\pi^n$ over $I_\delta$ and its complement.
On $I_\delta\cap\cP^n$ we use \eqref{eq:interior-generator-bound}, and on
$\cP^n\setminus I_\delta$ we use
the lower bound $\cL^n Z_s^n\ge -Cn$ from \eqref{eq:global-generator-bound} to see:
\begin{align*}
0
&=\E_{\pi^n}\big[(\cL^n Z_s^n)(M^n)\big]\\
&=\E_{\pi^n}\big[(\cL^n Z_s^n)(M^n)\one_{I_\delta}(M^n)\big]
 +\E_{\pi^n}\big[(\cL^n Z_s^n)(M^n)\one_{I_\delta^c}(M^n)\big]\\
&\ge
\E_{\pi^n}\left[
Z_s^n(M^n)
\left(c\cD^n(M^n)+\frac{s(\rho^n-\bar\rho)}{\sqrt n}-\frac Cn\right)
\one_{I_\delta}(M^n)
\right]
-Cn\,\E_{\pi^n}\big[\one_{I_\delta^c}(M^n)\big]\\
&=
c\,\E_{\pi^n}\big[Z_s^n(M^n)\cD^n(M^n)\one_{I_\delta}(M^n)\big]\\
&\quad+
\left(\frac{s(\rho^n-\bar\rho)}{\sqrt n}-\frac Cn\right)
\E_{\pi^n}\big[Z_s^n(M^n)\one_{I_\delta}(M^n)\big]
-Cn\,\pi^n(M^n\notin I_\delta).
\end{align*}
The cost estimate in Proposition~\ref{prop:cost-estimate} bounds the absolute value of
$s(\rho^n-\bar\rho)/\sqrt n$ by $C/n$. Using $Z_s^n\le1$ and the bound in
Lemma~\ref{lem:occupancy}, we obtain from the preceding display,
$$
c\E_{\pi^n}
{[Z_s^n(M^n){{\cD^n(M^n)}}\,\one_{I_\delta}(M^n)]}
\le C/n+Cne^{-cn}\le C/n.
$$
Combining this with the lower bound \eqref{eq:stationary-z-bounds} on $Z^n_s$,
we see that
$$
\E_{\pi^n}\big[\cD^n(M^n)\one_{I_\delta}(M^n)\big]
\le \frac1{c_*}
\E_{\pi^n}\big[Z_s^n(M^n)\cD^n(M^n)\one_{I_\delta}(M^n)\big]
\le \frac{C}{n}.
$$
It remains to bound $\cD^n(M^n)$ on $I^c_\delta$, which has probability {at most $Ce^{-cn}$} by Lemma~\ref{lem:occupancy}. The action bounds and the fact that $m,\bar m\in\cP$ imply
$$
\cA^n(m)
=\sum_{x}m_x|\alpha_x^n(m)-\bar a_x|^2
\le(d-1)(a_u-a_l)^2,
\qquad
|m-\bar m|^2\le2.
$$
Consequently,
$$
\cD^n(m)\le(d-1)(a_u-a_l)^2+2\le C
$$
uniformly in $n$, $m\in\cP^n$, and the chosen equilibrium.
Hence,
$$
\E_{\pi^n}\big[\cD^n(M^n)\one_{I_\delta^c}(M^n)\big]
\le C\,\pi^n(M^n\notin I_\delta)
\le Ce^{-cn}.
$$
Combining this with the bound on $I_\delta$ allows us to conclude
\begin{align*}
\E_{\pi^n}\big[\cD^n(M^n)\big]
=\E_{\pi^n}\big[\cD^n(M^n)\one_{I_\delta}(M^n)\big]
+\E_{\pi^n}\big[\cD^n(M^n)\one_{I_\delta^c}(M^n)\big]\le \frac Cn+Ce^{-cn}
\le \frac Cn.
\end{align*}
This proves Proposition~\ref{prop:stationary-estimate}.
\hfill\qed

\subsection{Proof of Proposition~\ref{prop:sharpness}}

Fix $\beta,\kappa>0$ and take $d=2$. In both states, let $f$
be the entropy cost from Example~\ref{ex:entropy}. Recall that
$$
\widehat a(x,0)=\frac{a_l+a_u}{2},
\qquad h(x,0)=-\beta\log 2,\qquad x\in[d].
$$
Define a coupling $F$ by
$$
F(x,m):=\kappa|m_1-1/2|,\qquad x\in[d].
$$
The coupling $F$ is independent of $x$, Lipschitz, and Lasry--Lions monotone. Indeed, we have
$$
(m-\nu)\cdot(F(m)-F(\nu))=0,\qquad \forall m,\nu\in\cP,
$$
so Assumption~\ref{asm} holds.
A direct computation using \eqref{eq:mfg} shows that the unique
normalized stationary mean-field equilibrium is
$$
\bar m=(1/2,1/2),\qquad \bar u=(0,0),\qquad
\bar\rho=-\beta\log 2.
$$

For each $n\ge2$, consider the symmetric stationary strategy
profile $\widetilde\alpha^n$ defined by
$$
\widetilde\alpha^{n,i}(\boldsymbol{x}):=\widehat a(x_i,0),
\qquad i\in[n],\quad \boldsymbol{x}\in[d]^n.
$$
Since all other players use constant transition rates, a
unilateral deviation cannot affect the law of their states. As the
coupling depends only on the empirical distribution of the other
players, the deviating player's expected coupling cost remains
unchanged. Moreover, the prescribed rate minimizes the action cost
pointwise. Consequently, $\widetilde\alpha^n\in\mathfrak{E}_n$.
Under $\widetilde\alpha^n$, the players' states evolve as
independent Markov chains, each with invariant distribution
$\bar m$. Consequently,
$$
\widetilde\pi^n=\bar m^{\otimes n}.
$$
Let $\widetilde {\boldsymbol X}^n=(\widetilde X^{n,1},\ldots,\widetilde X^{n,n})\sim\widetilde\pi^n$
and write
$$
\widetilde M^n:=m^n(\widetilde{\boldsymbol X}^n),\qquad
\widetilde\rho^n:=\rho^{n,\widetilde\alpha^n}.
$$
Define
$$
\xi_i:=2\one_{\{\tilde X^{n,i}=1\}}-1,\qquad
S_j:=\sum_{i=1}^j\xi_i,\qquad j\in[n].
$$
Then $\xi_1,\ldots,\xi_n$ are independent symmetric
$\{-1,1\}$-valued random variables. By definition,
$$
\widetilde M^n-\bar m=\frac{S_n}{2n}(1,-1),
\qquad
|\widetilde M^n-\bar m|=\frac{|S_n|}{\sqrt{2}\,n}.
$$
Similarly, the fraction of players in state $1$ among the
first $n-1$ players is $1/2+S_{n-1}/(2(n-1))$. Computing the average cost of player $n$ yields
$$
\widetilde\rho^n-\bar\rho
=\frac{\kappa}{2(n-1)}\E_{\tilde \pi^n}[|S_{n-1}|].
$$

It remains to estimate the moments of $S_j$. By independence,
$$
\E_{\tilde \pi^n}[S_j^2]=j,\qquad
\E_{\tilde \pi^n}[S_j^4]=3j^2-2j.
$$
H\"older's inequality implies
$$
\E_{\tilde \pi^n}[|S_j|]
\ge \frac{\E_{\tilde \pi^n}[S_j^2]^{3/2}}
         {\E_{\tilde \pi^n}[S_j^4]^{1/2}}
\ge \sqrt{\frac j3}.
$$
Combining these estimates, we conclude that
$$
\E_{\tilde \pi^n}[|\widetilde M^n-\bar m|^2]=\frac1{2n},\qquad 
\E_{\tilde \pi^n}[|\widetilde M^n-\bar m|]\ge\frac1{\sqrt{6n}},\qquad 
|\widetilde\rho^n-\bar\rho|\ge\frac{\kappa}{2\sqrt{3(n-1)}},
$$
as desired.
\hfill$\Box$

\subsection{Proof of Corollary~\ref{cor:relative-values}}

Recall that
$$
\widehat w^{n,i}
=v^{n,i}-\bar v^n(m^n)-\bar u_{x_i}+m^n\cdot\bar u,
\qquad
\cH=\frac1n\sum_{i=1}^n|\widehat w^{n,i}|^2.
$$
Since $\pi^n$ is invariant, $\E_{\pi^n}[\cL^n\cH]=0$.
Taking expectations in \eqref{eq:h-bounds} and using
\eqref{eq:main-discrepancy}, we obtain
$$
a_l\E_{\pi^n}[\cH]
\le C (\E_{\pi^n}[\cD^n(M^n)]+n^{-2})
\le\frac Cn.
$$
This proves \eqref{eq:relative-bias-rate}.

By symmetry of $\pi^n$ and equivariance of the relative values,
$\E_{\pi^n}[|\widehat w^{n,i}|^2]$ is independent of $i$.
Hence, for each $i\in[n]$,
$$
\E_{\pi^n}[|\widehat w^{n,i}|^2]
=\E_{\pi^n}[\cH]\le\frac Cn.
$$
Since
$$
(v^{n,i}-v^{n,j})-(\bar u_{x_i}-\bar u_{x_j})
=\widehat w^{n,i}-\widehat w^{n,j},
$$
we conclude that
$$
\E_{\pi^n}[|\widehat w^{n,i}-\widehat w^{n,j}|^2]
\le 2\E_{\pi^n}[|\widehat w^{n,i}|^2]
+2\E_{\pi^n}[|\widehat w^{n,j}|^2]
\le\frac Cn.
$$
This proves \eqref{eq:pairwise-relative-value-rate}.
\hfill$\Box$

\subsection{Proof of Corollary~\ref{cor:stationary-chaos}}

Fix $n\ge2$, $1\le k\le n$ and $\alpha^n\in\mathfrak{E}_n$.
As before, let $\boldsymbol X^n\sim\pi^n=\pi^{n,\alpha^n}$ and write
$M^n=m^n(\boldsymbol X^n)$.
By symmetry of $\alpha^n$ and uniqueness of the invariant law,
$\boldsymbol X^n$ is exchangeable.

Independently of $\boldsymbol X^n$, draw $k$ indices
$I_1,\ldots,I_k$ independently and uniformly from $[n]$.
Conditional on $\boldsymbol X^n$, the sampled states
$(X^{n,I_1},\ldots,X^{n,I_k})$ have law $(M^n)^{\otimes k}$.
On the other hand, conditional on the indices being distinct,
they have law $\pi_k^{n,\alpha^n}$ by exchangeability.
Hence, for every $E\subseteq[d]^k$,
$$
\E_{\pi^n}[(M^n)^{\otimes k}(E)]
\ge \P(I_1,\ldots,I_k\text{ are distinct})\,
\pi_k^{n,\alpha^n}(E).
$$
Applying this inequality to both $E$ and $E^c$ yields
$$
|\pi_k^{n,\alpha^n}(E)
-\E_{\pi^n}[(M^n)^{\otimes k}(E)]|
\le \sum_{1\le i<j\le k}\P(I_i=I_j)
=\frac{k(k-1)}{2n}.
$$

Next, by repeated application of the triangle
inequality, for every $m\in\cP$,
$$
\|m^{\otimes k}-\bar m^{\otimes k}\|_{\mathrm{TV}}
\le k\|m-\bar m\|_{\mathrm{TV}}
=\frac{k}{2}\sum_{x\in[d]}|m_x-\bar m_x|
\le\frac{k\sqrt d}{2}|m-\bar m|,
$$
where the last inequality follows from Cauchy--Schwarz.

Combining the two bounds and using
\eqref{eq:main-population-cost}, we conclude that
$$
\|\pi_k^{n,\alpha^n}-\bar m^{\otimes k}\|_{\mathrm{TV}}
\le\frac{k(k-1)}{2n}
+\frac{k\sqrt d}{2}\E_{\pi^n}[|M^n-\bar m|]
\le\frac{k(k-1)}{2n}+\frac{Ck}{\sqrt n}.
$$
Since $C$ is independent of $\alpha^n$, this proves
\eqref{eq:stationary-chaos}.
\hfill\qed

\section{Outlook}\label{sec:outlook}

We conclude by outlining promising directions for future research. A first direction is to study asymmetric finite-player equilibria. Our proof relies on permutation equivariance, in particular on the fact that players in the same state have equal relative values. Since this equality may fail at asymmetric equilibria, extending our estimates would require a different way to compare the players' relative values.
Next, for each fixed $n$ and any symmetric stationary Nash equilibrium,
positivity of the transition rates ensures exponential convergence
of the joint state process to stationarity. A natural question is
whether this convergence holds at a uniform exponential rate, i.e.,
whether
\begin{equation}\label{eq:outlook-convergence}
\sup_{\alpha^n\in\mathfrak{E}_n}\max_{\boldsymbol{x}\in[d]^n}
\|\operatorname{Law}_{\boldsymbol{x}}^{\alpha^n}
(\boldsymbol X_t^n)-\pi^{n,\alpha^n}\|_{\mathrm{TV}}
\le C_n e^{-\lambda t},\qquad t\ge0,
\end{equation}
for some $\lambda>0$ independent of $n$. Our stationary estimates
leave this question open. Finally, our second-moment estimate implies tightness of the stationary fluctuations $\sqrt n(M^n-\bar m)$. It would be interesting to establish convergence in distribution and investigate whether the limiting law depends on the choice of finite-player equilibria.

\appendix
\section{Proofs of Propositions~\ref{prop:nash} and~\ref{prop:mfg}}
\label{app:existence}

We start with a few elementary observations on the Poisson equation.
Let $Q$ be the generator of an irreducible Markov chain on a finite
state space $S$, and let $\pi$ be its unique invariant law. For a
running cost $g:S\to\R$, consider the Poisson equation
\begin{equation}\label{eq:app-poisson}
\lambda=g(s)+(Qu)(s),\qquad s\in S.
\end{equation}
A solution $(\lambda,u)$ consists of the \emph{long-run average cost} $\lambda\in\R$, and the \emph{relative value} $u:S\to\R$.
Averaging \eqref{eq:app-poisson} with respect to $\pi$ and using
$\pi Q=0$ yields 
$\lambda=\E_\pi[g]$.
Since the kernel of $Q$ consists of the constant functions, $u$ is
determined up to an additive constant. We fix this constant by imposing
$u(s_*)=0$ at a reference state $s_*\in S$. We take $s_*=(1,\ldots,1)$ in the finite-player game and
$s_*=1$ in the mean-field game. With this normalization, the linear system has a unique solution $(\lambda,u)$, which
depends continuously on $(Q,g)$. Taking $g$ to be the indicator of
each state in turn shows that $\pi$ also depends continuously on $Q$.

Fix $n\ge1$, and consider the set of all stationary strategy profiles $\alpha^n$ on $[d]^n$ with
$\alpha^{n,i}(\boldsymbol{x})\in A_{x_i}$. Their generators are given by
\eqref{eq:general-generator}.
These profiles form a finite product of compact action sets. Its image
under the continuous map $\alpha^n\mapsto L^{n,\alpha^n}$ is therefore
compact, and every generator in the image is irreducible because $a_l>0$.
By continuous dependence of the normalized solution on $(Q,g)$, there is a constant $C_n$
such that for every such generator and every $g$, the solution satisfies
\begin{equation}\label{eq:app-poisson-bound}
|\lambda|\le\|g\|_\infty,\qquad
\|u\|_\infty\le C_n\|g\|_\infty,\qquad n\ge1.
\end{equation}

For the next proof recall that, by \ref{asm:action-cost} and~\ref{asm:hamiltonian}, for each $p\in\R^{d-1}$, the minimum in
$$
h(x,p)=\min_{a\in A_x}\{f(x,a)+a\cdot p\}
$$
is attained uniquely at $\widehat a(x,p)=\mathrm{D}_ph(x,p)$. Both the
minimizing rate vector and the corresponding cost depend continuously
on $p$. 
Recall also from Lemma~\ref{lem:selector-costs} that
$|f(x,\widehat a(x,p))|\le M_0$ and $|F(x,m)|\le M_0$ uniformly
in $x,p,m$.

\begin{proof}[Proof of Proposition~\ref{prop:nash}]
Fix $n\ge2$. We first characterize the equilibria and then prove existence.

\emph{Step 1. Relative values under a fixed profile.}
Fix a symmetric stationary strategy profile
$\alpha^n=(\alpha^{n,i})_{i=1}^n$ and let $\pi^n=\pi^{n,\alpha^n}$ denote the corresponding invariant law. Recall from \eqref{eq:running-cost} that player $i$'s running
cost at $\boldsymbol{x}=(x_1,\ldots,x_n)$ is
$$
\ell^{n,i}(\boldsymbol{x})
=f(x_i,\alpha^{n,i}(\boldsymbol{x}))
 +F(x_i,\mu^{n,-i}(\boldsymbol{x})),
$$
where $\mu^{n,-i}(\boldsymbol{x})$ is the empirical distribution
of the other players' states. By symmetry, the average cost
$\rho^n=\E_{\pi^n}\ell^{n,i}$ is the same for all players.
Applying \eqref{eq:app-poisson} with $Q=L^{n,\alpha^n}$ and
$g=\ell^{n,i}$ yields the unique relative value $v^{n,i}:[d]^n\to\R$
satisfying the first and third equations in \eqref{eq:nash},
\begin{equation}\label{eq:app-profile}
\rho^n=\ell^{n,i}(\boldsymbol{x})
 +(L^{n,\alpha^n}v^{n,i})(\boldsymbol{x}),\qquad
v^{n,i}(1,\ldots,1)=0.
\end{equation}

Let $\sigma$ be a permutation of the players and write
$\sigma\boldsymbol{x}$ for the relabeled joint state, so that
$(\sigma\boldsymbol{x})_{\sigma(j)}=x_j$ for every $j\in[n]$.
By symmetry of $\alpha^n$, the function
$\boldsymbol{x}\mapsto v^{n,\sigma(i)}(\sigma\boldsymbol{x})$
solves \eqref{eq:app-profile} for player $i$ with the same normalization.
Uniqueness therefore implies
$$
v^{n,\sigma(i)}(\sigma\boldsymbol{x})=v^{n,i}(\boldsymbol{x}).
$$
Permuting the other players shows that $v^{n,i}(\boldsymbol{x})$
depends on $\boldsymbol{x}$ only through $x_i$ and $m^n(\boldsymbol{x})$.

\emph{Step 2. Optimality.}
We show that the second equation in \eqref{eq:nash} is equivalent
to the Nash inequalities in Definition~\ref{def:nash}.
Recall that $\Delta^iv^{n,i}(\boldsymbol{x})$ records the changes in
player $i$'s relative value for each possible jump from $x_i$.
Replacing their rates by $a\in A_{x_i}$, while keeping $v^{n,i}$ fixed,
changes the right-hand side of \eqref{eq:app-profile} by
$$
D_i(\boldsymbol{x},a)
:=f(x_i,a)-f(x_i,\alpha^{n,i}(\boldsymbol{x}))
  +\big(a-\alpha^{n,i}(\boldsymbol{x})\big)
   \cdot\Delta^iv^{n,i}(\boldsymbol{x}).
$$
By uniqueness of the minimizer in the Hamiltonian, the second equation
in \eqref{eq:nash} is equivalent to $D_i(\boldsymbol{x},a)\ge0$
for every $i$, $\boldsymbol{x}$ and $a\in A_{x_i}$.

Suppose player $i$ uses a possibly time-dependent Markov strategy
$\beta^{n,i}$ while the other players keep their strategies. Denote
the resulting profile by $\gamma^n=(\alpha^{n,-i};\beta^{n,i})$. Applying Dynkin's formula to
$v^{n,i}$
yields
$$
J_i^n(\boldsymbol{x},\gamma^n)-\rho^n
=\limsup_{T\to\infty}\frac1T
\E_{\boldsymbol{x}}^{\gamma^n}\int_0^T
D_i(\boldsymbol X_t^n,\beta^{n,i}(t,\boldsymbol X_t^n))\,\dt,
$$
where $J^n_i$ is as in  \eqref{eq:criterion}.
The boundary term vanishes after division by $T$ since $v^{n,i}$
is bounded. 

If the second equation in \eqref{eq:nash} holds, then $D_i\ge0$
for every player $i$, so $\alpha^n$ is a Nash equilibrium.
Conversely, if the second equation in \eqref{eq:nash} fails, then
$D_i(\boldsymbol y,a)<0$ for some $i$, 
$\boldsymbol y$, $a\in A_{y_i}$.
Let player $i$ use $a$ at $\boldsymbol y$ and retain their strategy
elsewhere. Under this stationary deviation, the integrand in the
preceding display vanishes outside $\boldsymbol y$ and is strictly
negative at $\boldsymbol y$. Since the resulting chain is irreducible,
its invariant law assigns positive mass to $\boldsymbol y$.
The deviation therefore strictly lowers player $i$'s average cost,
so that $\alpha^n$ is not a Nash equilibrium.

\emph{Step 3. Existence.}
Consider the space of functions $(r^{n,i})_{i=1}^n:[d]^n\to\R^n$
satisfying the normalization and permutation equivariance conditions
$$
r^{n,i}(1,\ldots,1)=0,\qquad
r^{n,\sigma(i)}(\sigma\boldsymbol{x})=r^{n,i}(\boldsymbol{x}),
$$
for every $i\in[n]$, $\boldsymbol{x}\in[d]^n$, and permutation
$\sigma$ of $[n]$. Equip this space with the norm
$\|r\|:=\max_i\|r^{n,i}\|_\infty$. Given such $r$, define
the symmetric stationary profile $\alpha_{r}^n$ by
$$
\alpha_{r}^{n,i}(\boldsymbol{x})
:=\widehat a(x_i,\Delta^ir^{n,i}(\boldsymbol{x})).
$$
Let $\rho_{r}^n$ and $T(r)$ denote the common average cost and the
family of normalized relative values under $\alpha_{r}^n$, respectively.
By Step~1, $T(r)$ satisfies the same normalization and permutation equivariance conditions as $r$.
Since the transition rates and running costs under $\alpha_{r}^n$
depend continuously on $r$, \eqref{eq:app-poisson} implies that $T$
is continuous. Moreover, the running costs are bounded in absolute
value by $2M_0$ by Lemma~\ref{lem:selector-costs}. Hence,
\eqref{eq:app-poisson-bound} yields
$$
|\rho_{r}^n|\le 2M_0,\qquad \|T(r)\|\le 2C_nM_0.
$$
The preceding bound shows that $T$ maps a sufficiently large closed ball into itself. Brouwer's fixed point theorem yields a fixed point $r$.
At such a fixed point, $r$ is the family of relative values under
$\alpha_{r}^n$. The second equation in \eqref{eq:nash} therefore holds
by definition of $\alpha_{r}^n$, so that Step~2 implies
$\alpha_{r}^n\in\mathfrak{E}_n$.
Conversely, by Step~2, the relative values of any
$\alpha^n\in\mathfrak{E}_n$ form a fixed point of $T$.
The preceding bounds therefore yield \eqref{eq:nash-fixed-n-bound}.
\end{proof}

\begin{proof}[Proof of Proposition~\ref{prop:mfg}]

\emph{Step 1. Existence.}
Fix $w\in\R^d$ with $w_1=0$ and $\mu\in\cP$.
For each $x\in[d]$, set
$$
a_x(w):=\widehat a(x,\Delta_xw).
$$
Let $A(w)$ be the corresponding rate matrix and denote its unique
invariant law by $\nu(w)$, so that $\nu(w)A(w)=0$.

Let $(\lambda,u)\in\R\times\R^d$ be the unique solution to the
normalized Poisson equation
$$
\lambda=f(x,a_x(w))+F(x,\mu)+(A(w)u)_x,\qquad x\in[d],
\qquad u_1=0.
$$
We seek a fixed point of the map
$$
T:(w,\mu)\mapsto(u,\nu(w)).
$$
By \ref{asm:lipschitz} and the continuity properties established above,
$T$ is continuous. Moreover, Lemma~\ref{lem:selector-costs}
and \eqref{eq:app-poisson-bound} with $n=1$ imply
$$
\|u\|_\infty\le 2C_1M_0.
$$
Choosing a sufficiently large closed ball $B$ in the subspace $\{w\in\R^d:w_1=0\}$, we have
$T(B\times\cP)\subseteq B\times\cP$. By Brouwer's fixed point theorem,
$T$ admits a fixed point $(\bar u,\bar m)$.

Let $\bar\rho$ be the corresponding average cost and set
$\bar a_x:=a_x(\bar u)$. Since
$(A(\bar u)\bar u)_x=\bar a_x\cdot\Delta_x\bar u$,
the Poisson equation and the definition of $\bar a_x$ imply
$$
\bar\rho=h(x,\Delta_x\bar u)+F(x,\bar m),\qquad x\in[d].
$$
Moreover, $\bar m=\nu(\bar u)$ implies $\bar m A(\bar u)=0$.
Thus, $(\bar\rho,\bar u,\bar m)$ solves \eqref{eq:mfg}.
Irreducibility implies $\bar m_x>0$ for every $x$, and~\ref{asm:hamiltonian}
implies $a_l<\bar a_{xz}<a_u$ for every $z\ne x$.

\emph{Step 2. Uniqueness.}
Let $(\rho,u,m)$ and $(\rho',u',m')$ be two solutions to
\eqref{eq:mfg} and set
$$
a_x:=\widehat a(x,\Delta_xu),\qquad
a'_x:=\widehat a(x,\Delta_xu').
$$
By definition of the Hamiltonian,
\begin{align*}
\rho'&\le f(x,a_x)+a_x\cdot\Delta_xu'+F(x,m')\\
     &=\rho+a_x\cdot\Delta_x(u'-u)+F(x,m')-F(x,m).
\end{align*}
By uniqueness of the minimizer, the inequality is strict whenever
$a_x\ne a'_x$. Multiplying by $m_x$, summing over $x$, and using
$mA(u)=0$ yields
$$
\rho'-\rho\le m\cdot(F(m')-F(m)).
$$
Since $m_x>0$ for every $x$,
equality holds if and only if $a_x=a'_x$ for every $x$.

Interchanging the two solutions and adding the resulting inequalities
yields
$$
0\le -(m-m')\cdot(F(m)-F(m'))\le0,
$$
where the last inequality follows from \ref{asm:monotonicity}. Equality must hold throughout, so $a_x=a'_x$ for every $x$.
Uniqueness of the invariant law of the common rate matrix implies
$m=m'$. Finally, $(\rho,u)$ and $(\rho',u')$ solve the same
normalized Poisson equation, so that $\rho=\rho'$ and $u=u'$.
\end{proof}

We conclude this section with the estimate on the empirical distributions used
in the proof of Theorem~\ref{thm:main}. Recall that $M_t^n=m^n(\boldsymbol X_t^n)$ and
$I_\delta=\{m\in\cP:\min_x m_x\ge\delta\}$.

\begin{Lem}[Occupancy estimate]\label{lem:occupancy}
There exist constants $\delta_0,c,C>0$, depending only on
$a_l,a_u,d$, such that the following estimates hold for
every $n\ge2$, stationary profile $\alpha^n$ with invariant law
$\pi^n$, and $0<\delta\le\delta_0$:
\begin{equation}\label{eq:appendix-occupancy}
\max_{\boldsymbol{x}\in[d]^n}
\P_{\boldsymbol{x}}^{\alpha^n}(M_1^n\notin I_\delta)
\le Ce^{-cn},
\qquad
\pi^n(M^n\notin I_\delta)\le Ce^{-cn}.
\end{equation}
\end{Lem}

\begin{proof}
We construct the joint state process $\boldsymbol X^n$ explicitly as follows.
Assign each player an independent Poisson clock of rate $da_u$.
At each ring, draw a state $z$ uniformly from $[d]$, and sample a uniform $[0,1]$-random
variable $U$. All draws are independent
of one another and of the clocks. If the joint state is
$\boldsymbol{x}$ when player $i$'s clock rings, we let player $i$
jump to $z$ if $z\ne x_i$ and
$$
U\le\frac{\alpha_z^{n,i}(\boldsymbol{x})}{a_u}.
$$
Then, the resulting jump rate from $x_i$ to $z\ne x_i$ is
$$
da_u\cdot\frac1d\cdot
\frac{\alpha_z^{n,i}(\boldsymbol{x})}{a_u}
=\alpha_z^{n,i}(\boldsymbol{x}),
$$
as required by \eqref{eq:general-generator}.

Fix $z\in[d]$. For $i\in[n]$, let $E_i^z$ be the event that player $i$'s clock rings at least
once during $[0,1]$ and that, at its last ring before time $1$,
the state drawn is $z$ and $U\le a_l/a_u$. Since all transition rates are bounded below
by $a_l$, we have $X_1^{n,i}=z$ on $E_i^z$, irrespective of
the other players' states.

The events $(E_i^z)_{i=1}^n$ are independent, as each depends
only on the respective player's clock and draws, and have
common probability
$$
p:=(1-e^{-da_u})\frac{a_l}{da_u}.
$$
Consequently,
$$
n(M_1^n)_z
\ge\sum_{i=1}^n\one_{E_i^z}
\sim\operatorname{Bin}(n,p).
$$
Setting $\delta_0:=p/2$, a classical Chernoff bound yields
$$
\P_{\boldsymbol{x}}^{\alpha^n}((M_1^n)_z<\delta)
\le e^{-np/8},
\qquad 0<\delta\le\delta_0,
$$
for any initial joint state $\boldsymbol{x}$.
A union bound over $z\in[d]$ yields the first estimate
in \eqref{eq:appendix-occupancy}. Integrating against $\pi^n$
and using its invariance yields the second.
\end{proof}

\section*{Funding}
A. Cohen acknowledges the support of the U.S. National Science Foundation, Grant DMS-2505998.

\section*{Statement on AI use}
The authors used OpenAI's Chat-GPT (versions 5 and 6) for proofreading and improving the presentation of the manuscript. The authors reviewed and edited the content as needed and take full responsibility for the submitted article.

\bibliographystyle{abbrvnat}
\bibliography{references-new}

\end{document}